\documentclass[11pt,oneside,reqno]{amsart}
\usepackage[english]{babel}
\usepackage{amsmath,amsfonts,amsthm,amssymb,amsbsy,upref,color,graphicx,amscd,hyperref,enumerate,bbm,comment, algorithm, algorithmic,dsfont}
\hypersetup{colorlinks,breaklinks,
            linkcolor=[rgb]{0,0,0},
            citecolor=[rgb]{0,0,0},
            urlcolor=[rgb]{0,0,0}}

\usepackage{xfrac,xcolor}
\usepackage{mathtools,url}
\usepackage{csquotes}		
\usepackage[shortlabels]{enumitem}

\usepackage{aliascnt}

\usepackage[active]{srcltx}
\usepackage{cases} %for accolades with numbered equations
\usepackage[shortlabels]{enumitem}
\usepackage{cancel}
\usepackage{braket}
\usepackage{amsthm}
\usepackage{enumitem}
\usepackage{cleveref}

\def\ds{\displaystyle}
\def\eps{{\varepsilon}}
\def\N{\mathbb{N}}

\def\R{\mathbb{R}}

\numberwithin{equation}{section}
\theoremstyle{definition}
\newtheorem{theo}{Theorem}[section]
\newtheorem{theorem}[theo]{Theorem}

\newtheorem{lemma}[theo]{Lemma}

\newtheorem{prop}[theo]{Proposition}

\theoremstyle{remark}
\newtheorem{remark}[theo]{Remark}

\def\XXint#1#2#3{{\setbox0=\hbox{$#1{#2#3}{\int}$ }
\vcenter{\hbox{$#2#3$ }}\kern-.6\wd0}}

\title[Parabolic segregated systems]{Uniqueness, asymptotics and rate of convergence of solutions to  parabolic segregated systems}
\author[F.~Lai, B.~Velichkov]{Federico Lai, Bozhidar Velichkov}

\address {Federico Lai \newline \indent
Dipartimento di Matematica, Universit\`a di Pisa \newline \indent
Largo Bruno Pontecorvo, 5, 56127 Pisa, Italy}
\email{federico.lai@phd.unipi.it}

\address {Bozhidar Velichkov \newline \indent
Dipartimento di Matematica, Universit\`a di Pisa \newline \indent
Largo Bruno Pontecorvo, 5, 56127 Pisa, Italy}
\email{bozhidar.velichkov@unipi.it}

\begin{document}

%, 49J45}
%\subjclass[2020] {}

\begin{abstract}
This paper is dedicated to the analysis of parabolic segregated
systems for the heat operator with right-hand sides, which are Lipschitz continuous with respect to the state functions. We prove that the solutions with prescribed initial and boundary data are unique and are asymptotic to the solution of the corresponding elliptic segregated problem, and we show that the rate of convergence is exponential in the time variable, with respect to both the $L^2$ and the $L^\infty$ norms; we also show that both the uniqueness and the asymptotic estimates are preserved along the elliptic regularization scheme of Audrito-Serra-Tilli. 
We also introduce a family of rescaled Weiss-type energies corresponding to the elliptic approximating functionals. For each of these functionals, we prove a monotonicity formula and an epiperimetric inequality at infinity, which provides a control on the oscillation of the approximated solution. Since our family of epiperimetric inequalities is uniform, we are able to pass this information to the limit solution of the parabolic segregated system. 
\end{abstract}

\maketitle
\setcounter{tocdepth}{1}
\tableofcontents

\section{Introduction} 
In this paper, we study  parabolic segregation problems that model the evolution of $k$ distinct strongly competing species occupying the same domain $\Omega\subset\R^d$. The state of  the system is represented by functions $u_j\in H^1(\Omega)$, $j=1,\dots,k$, describing the density of the corresponding species. The strong competition between the species is encoded in the segregation relation 
$$u_iu_j\equiv 0\quad\text{on}\quad\Omega\quad\text{for all}\quad i\neq j\in\{1,\dots,k\}.$$
The evolution (in time) of the state function 
$$u=(u_1,\dots,u_k):\Omega\times[0,+\infty)\to\R,$$
is described by the following system of differential inequalities
\begin{equation} \label{eqparseg1}
\begin{cases}
\begin{array}{rcll}
(\partial_t- \Delta)u_i &\le&f_i(u_i)& \quad\text{for}\quad i=1,\dots,k,\\
\ds(\partial_t -\Delta)\Big(u_i-\sum_{j \ne i}u_j\Big) &\ge& \ds f_i(u_i)-\sum_{j \ne i} f_j(u_j)& \quad\text{for}\quad i=1,\dots,k,
\end{array}
\end{cases}
\end{equation}
which hold in sense of distributions in $\Omega$, the nonlinearities $f_1,\dots,f_k$ being real Lipschitz functions vanishing in zero. We notice that in the elliptic setting nonlinearities of this type were considered for instance in \cite{ContiTerraciniVerzini2002,ContiTerraciniVerzini2003,ContiTerraciniVerzini20051,SoaveZilio2015}. 

\subsection{The elliptic problem} 
The elliptic counterpart of the evolution problem \eqref{eqparseg1} reads as 
\begin{equation} \label{eqellseg2}
\begin{cases}
\begin{array}{rcll}
- \Delta u_i &\le&f_i(u_i)& \quad\text{for}\quad i=1,\dots,k,\\
\ds-\Delta\Big(u_i-\sum_{j \ne i}u_j\Big) &\ge& \ds f_i(u_i)-\sum_{j \ne i} f_j(u_j)& \quad\text{for}\quad i=1,\dots,k,
\end{array}
\end{cases}
\end{equation}
and has been widely studied in the last decades (see for instance \cite{GS,ContiTerraciniVerzini2002,ContiTerraciniVerzini2003,ContiTerraciniVerzini20051,ContiTerraciniVerzini20052,SoaveZilio2015}) focusing also on the regularity of the free boundary (see \cite{OgnibeneVelichkov2024,OgnibeneVelichkov2025,OgnibeneVelichkov2026,CL2007,CL2008,CL2010}). It is known that solutions to this system can be obtained by minimizing the integral functional 
\begin{equation} \label{Jinfintr}
\mathcal{J}_\infty(u):=\int_\Omega \Big(\sum_{i=1}^k |\nabla u_i|^2 -2\sum_{i=1}^k F_i(u_i) \Big)\, dx,
\end{equation}
among all the segregated functions $u=(u_1,\dots,u_k)$ with prescribed boundary datum on $\partial\Omega$, where $F_i$ are the primitives of $f_i$. Under suitable hypothesis on $F_i$ there exists an unique minimizer of \eqref{Jinfintr} (see \cite{ContiTerraciniVerzini20052}, and \cref{l:distance-estimate} of this article) and  this minimizer can also be obtained (see \cite{ContiTerraciniVerzini20051}) as limit for $\beta \to +\infty$ of the following elliptic systems of competing species:
\begin{equation} \label{eqellseg1}
-\Delta u_i= f_i(u_i)-\beta u_i \sum_{j \ne i} a_{ij} u^2_j \quad i=1, \dots,k,
\end{equation}
where $A=(a_{ij})_{ij}$ is a fixed $k\times k$ symmetric matrix with strictly positive constant coefficients, taking for every $\beta>0$ the solution $u_\beta=(u_{\beta,1} \dots, u_{\beta,k})$ which is minimizer of the functional
\begin{equation*}
\mathcal{J}_\beta(u):=\int_\Omega \Big(\sum_{i=1}^k |\nabla u_i|^2 -2\sum_{i=1}^k F_i(u_i) +\frac{\beta}{2} \sum_{i \ne j} a_{ij}u_i^2u_j^2 \Big)\, dx,
\end{equation*}
among all $(v_1,\dots,v_k)\in H^1(\Omega)$ with prescribed boundary datum on $\partial \Omega$. 
\subsection{Existence of solutions to the parabolic segregation system}
The existence of solutions to the parabolic system \eqref{eqparseg1} was obtained by Dancer, Wang and Zhang \cite{DancerWangZhang2011,DancerWangZhang2012} and Audrito, Serra and Tilli \cite{AudritoSerraTilli2021}.

In \cite{DancerWangZhang2012}, Dancer, Wang and Zhang started from the natural parabolic counterpart of \eqref{eqellseg1}, which is the following Gross-Pitaevskii system 
\begin{equation} \label{eqparseg2}
\partial_tu_i-\Delta u_i= f_i(u_i)-\beta u_i \sum_{j \ne i} a_{ij} u^2_j \quad i=1, \dots,k, 
\end{equation}
and, passing to the limit as $\beta\to +\infty$, they obtained a solution of the system \eqref{eqparseg1}. In particular, this also shows that \eqref{eqparseg1} is the natural parabolic counterpart of \eqref{eqellseg2}.

In \cite{AudritoSerraTilli2021}, Audrito, Serra and Tilli  considered the following system, which is the elliptic regularization of \eqref{eqparseg2} in the sprit of Ilmanen \cite{Ilmanen1994}, De Giorgi \cite{DeGiorgi1996} and Serra-Tilli \cite{SerraTilli2012,SerraTilli2016}, used also in \cite{AudritoSanzPerela2024,Paiano_Velichkov2026,Lai2025}:
\begin{equation} \label{eqepsellseg1}
-\eps\partial_{tt}u_i+\partial_tu_i-\Delta u_i= f_i(u_i)-\beta u_i \sum_{j \ne i} a_{ij} u^2_j \quad i=1, \dots,k.
\end{equation}
In \cite{AudritoSerraTilli2021}, they showed that the solutions $v_{\eps,\beta}=(v_{\eps,\beta,1},\dots, v_{\eps,\beta,k})$ of this system converge, as $\beta\to +\infty$, to a solution $v_{\eps}=(v_{\eps,1},\dots,v_{\eps,k})$ of the system 
\begin{equation} \label{eqepsellseg2}
\begin{cases}
\begin{array}{rcll}
(-\eps\partial_{tt}+\partial_t- \Delta)u_i &\le&f_i(u_i)& \quad\text{for}\quad i=1,\dots,k,\\
\ds(-\eps\partial_{tt}+\partial_t -\Delta)\Big(u_i-\sum_{j \ne i}u_j\Big) &\ge& \ds f_i(u_i)-\sum_{j \ne i} f_j(u_j)& \quad\text{for}\quad i=1,\dots,k,
\end{array}
\end{cases}
\end{equation}
which is 
also a minimizer of the space-time functional
\begin{equation*}
\mathcal{F}_{\varepsilon}(v):=\int_0^{+\infty} \int_\Omega \frac{e^{-\frac{t}{\varepsilon}}}{\varepsilon} \sum_{i=1}^k \bigl(\varepsilon |\partial_t v_i|^2 + |\nabla v_i|^2 -2F_i(v_i)\bigr)  \, dxdt,
\end{equation*}
among all segregated functions with prescribed datum on $\partial(\Omega \times \mathbb{R}^+)$. 
Finally, again in \cite{AudritoSerraTilli2021}, they showed that, as $\eps\to0$, the segregated functions $v_\eps$ converge to a solution of the parabolic system \eqref{eqparseg1}.

\subsection{Main results - part I - uniqueness and asymptotic behavior}  
The aim of the present paper is twofold. From one side, we make  steps forward in the theory of the parabolic segregated systems \eqref{eqparseg1}, precisely, we prove the following results about the uniqueness and the asymptotic behavior of solutions $w$ of the parabolic segregated system \eqref{eqparseg1}, and of the Audrito-Serra-Tilli's elliptic regularizations $v_\varepsilon$.\medskip 

\noindent{\bf Uniqueness of solutions:}
\begin{itemize}
\item in {\bf \Cref{t:ell-reg-uniqueness}} we prove the uniqueness of the solutions $v_\varepsilon$ of \eqref{eqepsellseg2};\smallskip
%, of the elliptic regularized function; 
\item in {\bf \Cref{t:parabolic-uniqueness}} we prove the uniqueness of the solutions $w$ to the parabolic system \eqref{eqparseg1}; in particular, {\bf \Cref{t:parabolic-uniqueness}} generalizes the result of K. Wang and Z. Zhang \cite{WangZhang2010} to the case of parabolic systems with non-zero right-hand side and general boundary conditions;\smallskip
\item in {\bf \Cref{t:ell-barv-uniqueness}} we prove the uniqueness of the solutions to the elliptic problem \eqref{eqellseg2}.\medskip 
\end{itemize}

\noindent{\bf Asymptotics in time for solutions of the parabolic segregated system:}
%The main results of this article concerning the asymptotic in time to the stationary solution are: \\
\begin{itemize}
\item in {\bf \Cref{t:convvepsL2wH1}} we prove that the solutions $w(t)$ of the parabolic segregated system \eqref{eqparseg1} converge strongly in $L^2(\Omega)$ and weakly in $H^1(\Omega)$, as $t\to+\infty$, to the solution of the elliptic problem \eqref{eqellseg2} and we show that the rate of convergence is exponential in time;\smallskip 
%moreover, in the same theorem, we also prove the analogous result for the elliptic regularized functions $v_\varepsilon$ and we show that the rate of convergence is uniform in $\eps$;\smallskip
\item in {\bf \Cref{t:linf-est-par}} we use a De Giorgi type iteration at infinity to prove the exponential convergence of $w(t)$ in $L^\infty(\Omega)$-norm.\medskip
\end{itemize}

\noindent{\bf Asymptotics in time for the solutions $v_\eps$ of the elliptic regularization scheme:}

\begin{itemize}
\item in {\bf \Cref{t:convvepsL2wH1}} we prove that the elliptic regularized functions $v_\varepsilon(t)$, solutions to \eqref{eqepsellseg2}, converge in $L^2(\Omega)$, as $t\to+\infty$, to the solution of the elliptic problem \eqref{eqellseg2}, the rate of convergence being exponential and uniform in $\eps$;\smallskip 
\item in {\bf \Cref{t:linf-est-ell-reg}} we prove the exponential decay of the elliptic regularized functions $v_\eps(t)$ to the elliptic stationary solution of \eqref{eqellseg2} in $L^\infty(\Omega)$-norm.\smallskip
\end{itemize}

\subsection{Main results - part II - uniform epiperimetric inequalities at infinity} The second aim of the present paper is to introduce a new way for deducing quantitative information about the asymptotic behavior of the solutions to the parabolic problem \eqref{eqparseg1} from the elliptic regularization scheme \eqref{eqepsellseg2}. Precisely, 
\begin{itemize}
\item in {\bf \Cref{t:exponential-decay-time-derivative}} we show that the solutions $v_\eps$ of the elliptic regularization scheme \eqref{eqepsellseg2} satisfy the following estimate with constants $C_1,C_2$ uniform in $\eps$:
\begin{equation}\label{e:unif-est-intro}\int_{T}^{+\infty} \|\partial_t v_\varepsilon(t)\|_{L^2(\Omega)} \, dt \le {C}_1e^{-{C}_2 T}\quad\text{for all}\quad T\ge 0.
\end{equation}
Passing to the limit as $\eps\to0$, we obtain the following bound for the solutions $w(t)$ of the parabolic problem \eqref{eqparseg1}:
$$\int_{T}^{+\infty} \|\partial_t w(t)\|_{L^2(\Omega)} \, dt \le {C}_1e^{-{C}_2 T}\quad\text{for all}\quad T\ge 0,$$
which also provides an alternative approach to {\bf \Cref{t:convvepsL2wH1}}.
\end{itemize}
In order to obtain the uniform estimate \eqref{e:unif-est-intro}, in \Cref{s:epiperimetric}, we introduce a family of Weiss-type energies 
$$W_{\varepsilon}(T,v):=e^{\frac{T}{\varepsilon}}\int_T^{+\infty} \int_\Omega \frac{e^{-\frac{t}{\varepsilon}}}{\varepsilon} \Big\{ \varepsilon |\partial_t v|^2 + |\nabla v|^2 -2\sum_{i=1}^kF_i(v_i)  \Big\} \, dxdt,$$
and for each $\eps$, we prove an epiperimetric inequality at infinity for $W_\eps$. Precisely, in \Cref{l:epiperimetric-inequality}, we show that
\begin{equation*} %\label{e:epiperimetric-inequality}
W_\varepsilon(0,v_0)-\Theta \ge \big(1+ c \varepsilon\big)\big(W_\varepsilon(0,v_\varepsilon)-\Theta\big),
\end{equation*}
where: 
\begin{itemize}
\item[-] $v_0$ is the initial datum, extended as constant in time; 
\item[-] $v_\eps$ is the solution to \eqref{eqparseg2} with initial and boundary datum $v_0$; 
\item[-] $\Theta$ is the limit energy density of $v_\eps$ as $t\to+\infty$. 
\end{itemize}
The key feature in this family of the family of epiperimetric inequalities is that the constant $c$ is uniform in $\eps>0$. This is precisely what allows us to obtain the uniform oscillation estimate \eqref{e:unif-est-intro}. Finally, we remark that the existence of this uniform family of epiperimetric inequalities is a property of the elliptic regularization scheme for parabolic problems and can be applied also to other evolution problems with free interfaces.

\section{Functional setting and previous results} \label{s:funset}
In this section, we fix the notation and we recall the main known results in the setting of elliptic and parabolic segregation problems that we will use throughout the paper.

\subsection{Notation and functional setting}\label{sub:setting-notation}
In \Cref{subsub:notation-Omega}, \Cref{subsub:notation-nonlinearity} and \Cref{subsub:notation-v_0-g_0} we fix the notation for the ambient domain $\Omega$, for the nonlinearities appearing in the inequalities in the segregated system, and for the boundary and the initial conditions of the parabolic problem. In \Cref{subsub:notation-classe-S} we define the notion of solution to the parabolic segregated problem.  

\Cref{subsub:notation-functional-spaces} contains the definitions of all functional spaces of segregated functions that we will use throughout the paper. In \Cref{sub:setting-target-space-distance-function} we define the target space $\Sigma_k$ and the geodesic distance $d_{\Sigma_k}$, and we express some of the functional spaces from \Cref{subsub:notation-functional-spaces} in these terms.
\subsubsection{The domain $\Omega$}\label{subsub:notation-Omega}
In what follows, by $\Omega$ we will denote an open domain of finite measure in $\R^d$, $d \ge 1$. By $C(\Omega)$ we denote the Poincaré constant on $\Omega$. Precisely, 
\begin{equation}\label{e:Poincare-generale}
\int_\Omega\phi^2\,dx\le C(\Omega)^2\int_\Omega|\nabla \phi|^2\,dx\quad\text{for every}\quad \phi\in H^1_0(\Omega).
\end{equation}
Let $k \ge 1$ be a fixed integer. Given a vector-valued function $v:=(v_1, \dots , v_k)$, we write:
$$|\partial_tv|^2:= \sum_{i=1}^k |\partial_tv_i|^2\qquad\text{and} \qquad |\nabla v|^2:=\sum_{i=1}^k |\nabla v_i|^2.$$

\subsubsection{Nonlinearity}\label{subsub:notation-nonlinearity} 
Let $F:\R^k\to\R$ be a function of the form
\begin{equation}\label{e:definition-of-the-function-F}
\quad F(v)=(v_1, \dots , v_k)=\sum_{i=1}^k F_i(v_i),
\end{equation}
where $F_i : \mathbb{R} \to \mathbb{R}$, $i=1,\dots,k$, are functions that satisfy the following conditions:
\begin{equation} \label{ipF}
\begin{cases}
F_i \,\, \text{is $C^{1,1}$-class on $\mathbb{R}$}, \\
F_i \,\, \text{is non-increasing in $(1,+\infty)$}, \\
{\rm Lip}_{[0,1]}(F'_i) < \frac{1}{C(\Omega)^2},  \\
F'_i(0)=0, \\
F_i=0 \quad \text{in} (-\infty,0],
\end{cases}
\end{equation}
where:
\begin{itemize}
\item ${\rm Lip}_{[0,1]}(f):=\|F_i''\|_{L^\infty([0,1])}$ is the Lipschitz constant of $f$ in $[0,1]$;\smallskip
\item $C(\Omega)$ is the Poincaré constant of $\Omega$.
\end{itemize}
Furthermore, we will denote by $$L:=\max_{i=1,\dots,k} {\rm Lip}_{[0,1]}(F'_i),$$ 
the Lipschitz constant of all the functions $F'_i$, for $i=1,\dots,k$. \smallskip

Finally, for all $i=1 , \dots, k$, we will write 
$$f_i:=F'_i.$$
\subsubsection{Initial and boundary conditions}\label{subsub:notation-v_0-g_0}  In what follows we fix a function 
\begin{equation*}
v_0:=(v_{01}, \dots, v_{0k}) \in \big(H^1(\Omega)\big)^k,
\end{equation*}
that satisfies the bounds
\begin{equation}\label{e:condition-on-v_0-between-0-and-1}
%0 \le v_0 \le 1, \quad (\text{that is} \,\,
0 \le v_{0i} \le 1\quad\text{for all} \quad i=1\,, \dots, k,
\end{equation}
and the segregation conditions
\begin{equation}\label{e:condition-on-v_0-segregation}
v_{0i}\cdot v_{0j}=0 \quad \text{in}\quad \Omega, \quad \text{for every} \quad i \ne j.
\end{equation}
Given a function 
$\phi=(\phi_1,\dots,\phi_k)\in (H^1(\Omega))^k,$
we say that 
$$\phi=v_0\quad\text{on}\quad\partial\Omega,$$
if 
$$\phi_i-v_{0i}\in H^1_0(\Omega)\quad\text{for all}\quad i=1,\dots,k.$$
\subsubsection{Functional spaces}\label{subsub:notation-functional-spaces} Given an open set $\Omega\subset\R^d$, we define the functional space
\begin{align}
&\mathcal{U}:=\bigcap_{T>0} \Big(H^1(\Omega \times (0,T))\Big)^k;\label{e:def-U}
\end{align}
in other words, $\mathcal U$ is the space of all Lebesgue measurable functions 
$$v=(v_1,\dots,v_k):\Omega\times(0,+\infty)\to\R^k,$$ 
for which $v_i\in H^1(\Omega\times(0,T))$ for all $T>0$ and all $i=1,\dots,k$.\medskip 

We also define the space of segregated functions
\begin{align}
&\mathcal{U}_{seg}:=\Big\{v=(v_1, \dots, v_k) \in \mathcal{U} \, : \, v_i \cdot v_j=0 \, \text{ a.e. in } \, \Omega \times \mathbb{R}^+, \, \text{ for all } \, i \ne j\Big\}.\label{e:def-U-seg-senza-g-0-v-0}
\end{align}
Next, given a segregated function $v_0\in \mathcal{U}_{seg}$, we define the following spaces of functions with boundary values $v_0$ 
\begin{align}
\mathcal{U}(v_0)&:=\Big\{v \in \mathcal{U} \, : \, v(\cdot,0)=v_0\,, \quad v(\cdot,t)-v_0\in (H^1_0(\Omega))^k \, \text{ for a.e. } \, t>0\Big\}; \label{e:def-U-v_0-g_0}\\
\mathcal{U}_{seg}(v_0)&:=\mathcal{U}_{seg}\cap \mathcal{U}(v_0).
\label{e:def-U-seg-con-g-0-v-0}
\end{align}
Analogously, we define the time-independent (elliptic) spaces  
\begin{align}
\mathcal{U}^{ell}_{seg}&:=\Big\{v=(v_1, \dots, v_k) \in (H^1(\Omega))^k \,: \, v_i \cdot v_j=0 \, \text{ a.e. in } \, \Omega \, \text{ for all } \, i \ne j\Big\};\label{e:def-U-ell-seg}\\
\mathcal{U}^{ell}_{seg}(v_0)&:=\Big\{v=(v_1, \dots, v_k) \in \mathcal{U}^{ell}_{seg}\, :\,\, v-v_0\in (H^1_0(\Omega))^k\Big\}.\label{e:def-U-ell-seg-v_0}
\end{align}
We notice that, for all $\Omega$ and $k$, we have the inclusion $\mathcal{U}^{ell}_{seg}\subset \mathcal{U}_{seg}$. Furthermore, when $v_0\in \mathcal{U}^{ell}_{seg}$, we also have the inclusion $\mathcal{U}^{ell}_{seg}(v_0)\subset \mathcal{U}_{seg}(v_0)$.

\subsubsection{The class $S$ of parabolic segregated solutions}\label{subsub:notation-classe-S}
Finally, given a family of Lipschitz functions 
$$f_i:\R\to\R,\quad i=1,\dots,k,$$
we define the class $\mathcal{S} \subset \mathcal{U}_{seg}$ as the space of functions $v=(v_1, \dots, v_k)\in \mathcal{U}_{seg}$ that satisfy the system of differential inequalities 
\begin{equation}\label{e:definition-class-S-system}
\begin{cases}
(\partial_t- \Delta)v_i \le f_i(v_i), \quad i=1,\dots,k \\
(\partial_t -\Delta)(v_i-\sum_{j \ne i}v_j) \ge f_i(v_i)-\sum_{j \ne i} f_j(v_j), \quad i=1,\dots,k,
\end{cases}
\end{equation}
where each of the inequalities is intended in weak sense. Precisely, given functions 
$$\varphi,f:\Omega\times(0,+\infty)\to\R,$$ 
such that 
$$\varphi\in H^1(\Omega\times(0,T))\quad\text{and}\quad f\in L^2(\Omega\times(0,T))\quad\text{for all}\quad T>0,$$
we say that 
$$(\partial_t- \Delta)\varphi\ge f\quad\text{in}\quad \Omega\times(0,+\infty),$$
in a weak (distributional) sense, if
$$\int_0^{+\infty}\int_\Omega\Big(\psi(x,t)\partial_t\varphi(x,t)+\nabla _x\psi(x,t)\cdot\nabla_x\varphi(x,t)\Big)\,dx\,dt\ge \int_0^{+\infty}\int_\Omega f(x,t)\psi(x,t)\,dx\,dt,$$
for all nonnegative functions $\psi\in C^\infty_c(\Omega\times(0,+\infty))$.

\subsubsection{Target space and distance function}\label{sub:setting-target-space-distance-function} 
Given an integer $k\ge 1$, we define the space  
$$\Sigma_k:=\Big\{(x_1,\dots,x_k)\in \R^k\ :\ x_i\ge 0\ \text{for all}\ i,\ x_ix_j=0\ \text{for all}\ i\neq j\Big\}.$$
Taking two points 
$$\bar{x}:=(\bar{x}_1,\dots, \bar{x}_k),\ \bar{y}:=(\bar{y}_1, \dots, \bar{y}_k)\in\Sigma_k,$$
we define the geodesic distance 
$$d_{\Sigma_k}(\bar{x},\bar{y})(x):=\sum_{i=1}^k |\bar{x}_i-\bar{y}_i|,$$ 
which can also be written as follows:
\begin{equation} \label{d-distance}
d_{\Sigma_k}(\bar{x},\bar{y})=
\begin{cases}
|\bar{x}_i-\bar{y}_i| \quad \text{if} \quad \bar{x}_i>0, \, \bar{y}_i>0, \\
\bar{x}_i+\bar{y}_j \quad \text{if} \quad \bar{x}_i>0, \, \bar{y}_j>0 \quad i \ne j, \\
\bar{x}_i \quad \text{if} \quad \bar{x}_i>0, \, \bar{y}=0, \\
\bar{y}_i \quad \text{if} \quad \bar{x}=0, \, \bar{y}_i>0, \\
0 \quad \text{otherwise}.
\end{cases}
\end{equation}
Given an open set $\Omega$, we can identify the functions $v=(v_1,\dots,v_k):\Omega\to\Sigma_k$ with the functions $v=(v_1,\dots,v_k):\Omega\to\R^k$ satisfying the segregation condition $v_iv_j\equiv 0$ for all $i\neq j\in\{1,\dots,k\}$. We will sometimes use the notation
$$H^1(\Omega;\Sigma_k):=\mathcal U_{seg}^{ell}\,,$$
and we will refer to the survey \cite{OgnibeneVelichkov2025} for a further discussion on the meaning and the role of $\Sigma_k$ and $H^1(\Omega;\Sigma_k)$. We notice that, in these terms, the space of segregated space-time functions $\mathcal U_{seg}$ can also be written in the form 
$$\mathcal U_{seg}=\bigcap_{T\in (0,+\infty)}H^1(\Omega\times(0,T);\Sigma_k).$$
Finally, we notice that if 
$$u,v\in H^1(\Omega;\Sigma_k),$$
then the distance function $d_{\Sigma_k}(u,v):\Omega\to\R$ is in $H^1(\Omega)$. In particular, given $v_0\in H^1(\Omega;\Sigma_k)$, the spaces $\mathcal U_{seg}(v_0)$ and $\mathcal U_{seg}^{ell}(v_0)$ can be equivalently defined as:
$$\mathcal U_{seg}^{ell}(v_0)=\Big\{v\in H^1(\Omega;\Sigma_k)\ :\ d_{\Sigma_k}(v,v_0)\in H^1_0(\Omega)\Big\},$$
and 
$$\mathcal U_{seg}(v_0)=\Big\{v\in \mathcal U\ :\ d_{\Sigma_k}(v(\cdot,t),v_0)\in H^1_0(\Omega)\quad\text{for almost all}\quad t>0\Big\}.$$

\subsection{Existence of solutions and elliptic regularization scheme}\label{sub:setting-existence-of-selection}
In this subsection we briefly recall the main  existence results and the elliptic regularization scheme from \cite{AudritoSerraTilli2021}. We recall the following definition, which we will need only to state the already known results from \cite{AudritoSerraTilli2021}.
For every $\varepsilon \in (0,1)$, and $\beta>0$, we define the following class of functionals $$\mathcal{F}_{\varepsilon,\beta}:\mathcal{U} \to {\mathbb{R}}\cup\{+\infty\},$$
\begin{equation}\label{e:def-F-eps-beta}
\mathcal{F}_{\varepsilon, \beta}(v):=\int_0^{+\infty} \int_\Omega \frac{e^{-\frac{t}{\varepsilon}}}{\varepsilon} \Big\{ \varepsilon |\partial_t v|^2 + |\nabla v|^2 -2F(v) + \frac{\beta}{2} \braket{v^2,Av^2} \Big\} \, dxdt,
\end{equation}
where $\mathcal U$ is defined in \eqref{e:def-U} and where we used the following notation from \cite{AudritoSerraTilli2021}
$$\braket{v^2, Av^2}:=\sum_{i,j=1}^k a_{ij}v^2_iv^2_j,$$
$A:=(a_{ij})_{i,j}$ being a $k \times k$ symmetric matrix satisfying $a_{ii}=0$ and $a_{ij}>0$ if $i \ne j$.\smallskip

In \cite{AudritoSerraTilli2021} was proved that, for every $\varepsilon \in (0,1)$ and $\beta >0$, there exists a minimizer $v_{\varepsilon, \beta}$ of $\mathcal{F}_{\varepsilon, \beta}$ in the class $\mathcal{U}(v_0)$. Moreover, thanks to the  uniform estimates in \cite{AudritoSerraTilli2021} for $v_{\varepsilon, \beta}$, one can find subsequences converging, for $\beta \to +\infty$ and then for $\varepsilon \to 0$, to a limit function $w$ in the class $S$.

Here below, we briefly recall the results from \cite{AudritoSerraTilli2021} that we use in the present paper. We notice that in \cite{AudritoSerraTilli2021} the domain $\Omega$ is assumed to be bounded and smooth, but the whole argument only requires $\Omega$ to be an open set of finite Lebesgue measure, so we give all the statements of the results from \cite{AudritoSerraTilli2021} with these conditions on $\Omega$. 

\begin{theorem}[Theorem 2.1 of \cite{AudritoSerraTilli2021}] \label{teo1audsertil}
Let $\Omega$ be an open set of finite measure in $\R^d$. Then, for every $\varepsilon \in (0,1)$, $\beta >0$, $k\in\N$, and $v_0=(v_{01},\dots,v_{0k})\in \mathcal U_{seg}^{ell}$ satisfying
$$0\le v_{0j}\le 1\quad\text{for all}\quad j=1,\dots,k,$$ 
the functional $\mathcal{F}_{\varepsilon, \beta}$ has a minimizer in the space $\mathcal{U}(v_0)$ defined in \eqref{e:def-U-v_0-g_0}. Moreover, every minimizer $v=(v_1, \dots v_k)$ satisfies $0 \le v_j \le 1$ in $ \Omega \times \mathbb{R}^+$, for every $j=1, \dots,k$.
\end{theorem}
\begin{theorem}[Theorem 2.2 of \cite{AudritoSerraTilli2021}] \label{teo2audsertil}
Let $\Omega$ be an open set of finite measure in $\R^d$. Let $\varepsilon \in (0,1)$, $\beta >0$, $k\in\N$, and let $v_0=(v_{01},\dots,v_{0k})\in \mathcal U_{seg}^{ell}$ be such that
$$0\le v_{0j}\le 1\quad\text{for all}\quad j=1,\dots,k.$$ 
Let $v_{\varepsilon,\beta}$ be a minimizer of the functional $\mathcal{F}_{\varepsilon, \beta}$ from \eqref{e:def-F-eps-beta} in the class $\mathcal{U}(v_0)$ defined in \eqref{e:def-U-v_0-g_0}. Then
\begin{equation}
\int_\tau^{\tau+T} \int_\Omega |\nabla v_{\varepsilon, \beta}|^2 + \beta \braket{v^2_{\varepsilon, \beta},Av^2_{\varepsilon, \beta}} \, dxdt \le CT \quad \forall \tau \ge0, \quad \forall T \ge \varepsilon, 
\end{equation}
\begin{equation}
||v_{\varepsilon, \beta}||_{L^\infty(\Omega \times \mathbb{R}^+)^k} \le C,
\end{equation}
\begin{equation}
\int_0^{+\infty} \int_\Omega |\partial_t v_{\varepsilon, \beta}|^2 \, dxdt \le C,
\end{equation}
for some constant C independent of $\varepsilon \in (0,1)$ and $\beta>0$.
\end{theorem}
The next result from \cite{AudritoSerraTilli2021} shows that,  as $\beta\to+\infty$, the minimizers $v_{\eps,\beta}$ from \Cref{teo2audsertil} converge as a segregated function $v_\eps$ that minimizes the following space-time functional $$\mathcal{F}_{\varepsilon}:\mathcal{U}_{seg} \to {\mathbb{R}}\cup\{+\infty\},$$
\begin{equation}\label{e:definition-of-F-eps}
\mathcal{F}_{\varepsilon}(v):=\int_0^{+\infty} \int_\Omega \frac{e^{-\frac{t}{\varepsilon}}}{\varepsilon} \Big\{ \varepsilon |\partial_t v|^2 + |\nabla v|^2 -2F(v)  \Big\} \, dxdt, 
\end{equation}
where $\mathcal U_{seg}$ is defined in \eqref{e:def-U-seg-senza-g-0-v-0}.
\begin{theorem} [Theorem 2.3 of \cite{AudritoSerraTilli2021}] \label{teo3audsertil}
Let $\Omega$ be an open set of finite measure in $\R^d$, $\varepsilon \in (0,1)$, $\beta >0$, $k\in\N$. Let $v_0=(v_{01},\dots,v_{0k})\in \mathcal U_{seg}^{ell}$ be such that
$$0\le v_{0j}\le 1\quad\text{for all}\quad j=1,\dots,k,$$ 
and let $v_{\varepsilon,\beta}$ be a minimizer of the functional $\mathcal{F}_{\varepsilon, \beta}$ from \eqref{e:def-F-eps-beta} in the space  $\mathcal{U}(v_0)$ defined in \eqref{e:def-U-v_0-g_0}.
Then, for every fixed $\varepsilon \in (0,1)$, the following holds:
\begin{itemize}
\item there exist a subsequence $\beta_n \to +\infty$ and a function $v_\varepsilon \in \mathcal{U}_{seg} \cap L^\infty(\Omega \times (0,+\infty))^k$ such that, as $n \to +\infty$,
\begin{equation} \label{conv1audsertil}
v_{\varepsilon,\beta_n} \to v_\varepsilon \quad \text {strongly in $\mathcal{U}$, and pointwise a.e. in $\Omega \times \mathbb{R}^+$.}
\end{equation}
\item every such function $v_\varepsilon$ satisfies the estimates:
\begin{equation} \label{stimave1}
\int_\tau^{\tau+T} \int_\Omega |\nabla v_\varepsilon|^2 \, dxdt \le CT \quad \forall \tau \ge0, \quad \forall T \ge \varepsilon, 
\end{equation}
\begin{equation} \label{stimave2}
\|v_\varepsilon\|_{L^\infty(\Omega \times \mathbb{R}^+)^k} \le C,
\end{equation}
\begin{equation} \label{stimave3}
\int_0^{+\infty} \int_\Omega |\partial_t v_\varepsilon|^2 \, dxdt \le C,
\end{equation}
for some constant C independent of $\varepsilon \in (0,1)$;\smallskip
\item the function $v_\varepsilon$ is a minimizer of the functional $\mathcal F_\eps$ from \eqref{e:definition-of-F-eps}
in the class $\mathcal{U}_{seg}(v_0)$ of segregated functions with boundary conditions $v_0$ (defined in \eqref{e:def-U-seg-senza-g-0-v-0}).
\end{itemize}
Furthermore, there exist a sequence $\varepsilon_n \to 0$ and a function $w \in \mathcal{U}_{seg} \cap L^\infty(\Omega \times (0,+\infty))^k$ such that, as $n \to +\infty$,
\begin{equation} \label{conv2audsertil}
v_{\varepsilon_n} \rightharpoonup w \quad \text {weakly in $\mathcal{U}$, and pointwise a.e. in $\Omega \times \mathbb{R}^+$.}
\end{equation}
Finally, $w \in \mathcal{S}$, where $\mathcal S$ is the class of parabolic segregated solutions in the sense of \eqref{e:definition-class-S-system}.
\end{theorem}

Finally, we recall the following technical lemma from \cite{AudritoSerraTilli2021}, which states that the limit functions $v_\eps$ from the previous theorem satisfy a system of differential inequalities similar to \eqref{e:definition-class-S-system}. Combined with our uniqueness result \Cref{t:ell-reg-uniqueness} from \Cref{s:asymptotic-decay}, \Cref{lem53audsertil} shows that the limit functions $v_\eps$ are uniquely determined by the data of the problem ($\eps$, the domain $\Omega$, the number of components $k\in\N$, the boundary datum $v_0$, the nonlinearity $F$) and not on the specific subsequence $\beta_n$ from \eqref{conv1audsertil}; this allows to remove the concavity assumption in \cite[Remark 5.2]{AudritoSerraTilli2021}. 

\begin{lemma}[Lemma 5.3 of \cite{AudritoSerraTilli2021}] \label{lem53audsertil}
Let $\Omega$ be an open set of finite measure in $\R^d$, $k\in\N$, $\varepsilon \in (0,1)$, and $v_0=(v_{01},\dots,v_{0k})\in \mathcal U_{seg}^{ell}$ be such that
$$0\le v_{0j}\le 1\quad\text{for all}\quad j=1,\dots,k.$$ 
If $v_\varepsilon\in \mathcal U_{seg}(v_0)$ is the minimizer of $\mathcal{F}_\varepsilon$ in $\mathcal{U}_{seg}(v_0)$ obtained in \eqref{conv1audsertil}, then $v_\varepsilon$ solves the following system in distributional sense in $\Omega\times(0,+\infty)$:
\begin{equation*}
\begin{cases}
(-\varepsilon\partial_{tt}+\partial_t- \Delta)v_i \le f_i(v_i), \quad i=1,\dots,k \\
(-\varepsilon\partial_{tt}+\partial_t -\Delta)(v_i-\sum_{j \ne i}v_j) \ge f_i(v_i)-\sum_{j \ne i} f_j(v_j), \quad i=1,\dots,k.
\end{cases}
\end{equation*}
\end{lemma}

\subsection{The elliptic problem}\label{sub:notation-elliptic} 
As in previous section, we fix an open set $\Omega\subset\R^d$ of finite Lebesgue measure, a function $F:\R^k\to\R$ of the form \eqref{e:definition-of-the-function-F}, and a boundary datum $v_0=(v_{01},\dots,v_{0k})\in \mathcal U_{seg}^{ell}$ with $$0\le v_{0j}\le 1\quad\text{for all}\quad j=1,\dots,k.$$ 
Let $w\in \mathcal U_{seg}$ be a solution of the system \eqref{e:definition-class-S-system} with boundary datum $v_0$ and let $v_\eps\in \mathcal U_{seg}$ be a solution of the system in \Cref{lem53audsertil} with the same boundary datum $v_0$. In \Cref{s:asymptotic-decay}, we will show that both  $v_\eps(t,\cdot):\Omega\to\Sigma_k$ and $w(t,\cdot):\Omega\to\Sigma_k$ converge, as $t\to+\infty$, to the minimizer (among all segregated functions with boundary datum $v_0$) of the following variational functional: 
$$\mathcal J_\infty:(H^1(\Omega))^k\to\R,$$
\begin{equation}\label{e:defintion-of-J-infty}
\mathcal J_\infty(v):=\int_\Omega|\nabla v|^2-2F(v)\,dx\qquad\text{for all}\qquad v\in (v_1,\dots,v_k)\in (H^1(\Omega))^k.
\end{equation}
The properties of the minimizers of $\mathcal J_\infty$ and of their nodal sets have been  widely studied in the last decades, we refer to the survey \cite{OgnibeneVelichkov2025} and the references therein. In the next theorem, we gather some of the known results about the existence and the regularity of solutions to this elliptic problem. 

\begin{theorem}[Existence and regularity of variational solutions]\label{t:regularity-variationa-solutions}
Let $\Omega$ be an open set of finite measure in $\R^d$ and let $v_0=(v_{01},\dots,v_{0k})\in \mathcal U_{seg}^{ell}$. Let $F:\R^k\to\R$ be a function of the form \eqref{e:definition-of-the-function-F}, where the functions $F_i:[0,+\infty)\to\R$ satisfy the conditions \eqref{ipF}. Then, there is a minimizer $\bar v=(\bar v_1,\dots,\bar v_k)\in \mathcal U_{seg}^{ell}(v_0)$ of the variational problem 
\begin{equation}\label{e:variational-problem-per-v-bar}\min\Big\{\mathcal J_\infty(v)\ :\ v\in \mathcal U_{seg}^{ell}(v_0)\Big\}.
\end{equation}
Furthermore, if $\bar v$ is a solution of \eqref{e:variational-problem-per-v-bar}, then the following holds.  \begin{enumerate}[(i)]
\item $\bar v$ satisfies the following inequalities in distributional sense in $\Omega$
\begin{equation}
\begin{cases}
-\Delta \bar{v}_i \le f_i(\bar v_i) \quad \forall \, i=1,\dots,k, \\
-\Delta(\bar{v}_i-\sum_{j \ne i} \bar{v}_j) \ge f_i(\bar{v}_i)-\sum_{j \ne i} f_j(\bar{v}_j) \quad \forall \, i=1, \dots,k,
\end{cases}
\end{equation}
where as usual we set $f_i=F_i'$;\smallskip
\item On each connected component of $\Omega$, where $\bar v$ is not trivial ($\bar v\not\equiv0$), the nodal set $\mathcal N:=\{\bar v=0\}\cap\Omega$ has Lebesgue measure zero and locally finite $(d-1)$-dimensional Hausdorff measure; moreover, there is a set $\bar S\subset \{\bar v=0\}\cap\Omega$ of Hausdorff dimension $d-2$ such that for all points $x_0\in \mathcal N\setminus \mathcal S$ there is a ball $B_\rho(x_0)$ such that: 
\begin{itemize}
\item $B_\rho(x_0)\subset\Omega$ and $B_\rho(x_0)\cap \mathcal S=\emptyset$;
\item $B_\rho(x_0)\setminus \mathcal N=\{v_i>0\}\cap\{v_j>0\}\cap B_\rho(x_0)$ for some indices $i\neq j\in\{1,\dots,k\}$;
\item$\mathcal N\cap B_\rho(x_0)$ is a $C^{1}$ regular manifold. 
\end{itemize}
\end{enumerate}
\end{theorem}

\section{Uniqueness and $L^2$-asymptotic decay to the limit function}\label{s:asymptotic-decay}

In this section we show that, given a nonlinearity $(F_1,\dots,F_k)$ as in \eqref{ipF} and given a segregated function $v_0\in (H^1(\Omega))^k$, we have the following: 
\begin{itemize}
\item the solution $v_\varepsilon$ of the elliptic regularization problem, with boundary datum $v_0$ on the parabolic domain $\Omega\times[0,+\infty)$, is unique (\Cref{t:ell-reg-uniqueness});\smallskip
\item the solution $w$ of the parabolic segregation problem, with initial (at $t=0$) and boundary (on $\partial\Omega$) datum $v_0$, is unique (\Cref{t:parabolic-uniqueness});\smallskip
\item the solution $\bar v$ of the elliptic segregation problem , with boundary datum $v_0$ on $\partial\Omega$, is unique (\Cref{t:ell-barv-uniqueness}). 
\end{itemize}
We also find an exponential decay as $t\to+\infty$, in $L^2$-norm, of the parabolic solution $w$ and of the elliptic regularized functions $v_\varepsilon$ to the elliptic stationary solution $\bar{v}$, showing that this exponential decay is  uniform in $\varepsilon$ (\Cref{t:convvepsL2wH1}). \smallskip

To prove these results, we proceed in two steps. First, we find differential inequalities for the functions $d_\varepsilon:=d_{\Sigma_k}(v_\eps,\bar v)$ (\Cref{e:diffin-eps-distance}) and $d_\infty:=d_{\Sigma_k}(w,\bar v)$ (\Cref{e:subcaloricity-distance}), where $d_{\Sigma_k}$ is the geodesic distance in $\Sigma_k$ defined in \Cref{sub:setting-target-space-distance-function}. Then, using these differential inequalities, we prove the continuous dependence on initial data for $w$ and $v_\varepsilon$ (\Cref{dip-con-in-dat}). The uniqueness results (\Cref{t:ell-reg-uniqueness}, \Cref{t:parabolic-uniqueness}, \Cref{t:ell-barv-uniqueness}) and the asymptotic decay estimates (\Cref{t:convvepsL2wH1}) are direct consequences of the continuous dependence on initial data.

\begin{lemma}[Differential inequality for $d_\varepsilon$] \label{e:diffin-eps-distance}
Let $\Omega$ be an open set of finite measure in $\R^d$, $d \ge 1$, and let $k \ge 1$ be a fixed integer.
    For every fixed $\varepsilon \in (0,1)$, let $u:=(u_1,\dots,u_k)\in \mathcal U_{seg}$ and $v:=(v_1, \dots, v_k)\in \mathcal U_{seg}$ be segregated functions, with $\mathcal U_{seg}$ as in \eqref{e:def-U-seg-senza-g-0-v-0}, that are weak solutions of:
    \begin{equation}\label{e:definition-class-epsappr-system}
\begin{cases}
(-\varepsilon\partial_{tt}+\partial_t- \Delta)v_i \le f_i(v_i), \quad i=1,\dots,k \\
(-\varepsilon\partial_{tt}+\partial_t -\Delta)(v_i-\sum_{j \ne i}v_j) \ge f_i(v_i)-\sum_{j \ne i} f_j(v_j), \quad i=1,\dots,k \\
0 \le v_i \le 1 \quad i=1, \dots,k.
\end{cases}
\end{equation}
    Let $d_\varepsilon:\Omega\times\R^+\to\R$ be the geodesic distance from $u$ to $v$ in $\Sigma_k$:
    \begin{equation*}
        d_\varepsilon(x,t):=\sum_{i=1}^k |u_i(x,t)-v_i(x,t)|.
    \end{equation*}
    Then, $d_\varepsilon$ solves, in sense of distributions in $\Omega \times \mathbb{R}^+$,
    \begin{equation} \label{diffin-of-eps-distance}
    -\varepsilon\partial_{tt}d_\varepsilon+\partial_t d_\varepsilon -\Delta d_\varepsilon-Ld_\varepsilon \le 0,
    \end{equation}
    where $L$ is the Lipschitz constant of the functions $f_i$.
\end{lemma}
\begin{proof}
For simplicity, given a Lebesgue measurable set $A\subset\Omega\times(0,+\infty)$, we will denote by $\widetilde H^1_0(A)$ the space of all functions $\phi\in H^1_0(\Omega\times(0,+\infty))$ such that $\phi=0$ Lebesgue almost-everywhere on $(\Omega\times(0,+\infty))\setminus A$; we notice that $\widetilde H^1_0(A)$ is a closed subspace of $H^1_0(\Omega\times(0,+\infty))$.\medskip

\noindent{\bf Step 1.} We first prove that, for every fixed $\delta >0$, the function $d_\varepsilon$ is a weak solution of \eqref{diffin-of-eps-distance} in the set $\{d_\varepsilon>\delta\}$. Precisely, we will show that 
\begin{equation} %\label{e:diffin-of-eps-distance-weak-formulation}
\int_{\Omega\times\R^+} \eta(x,t)\Big(\partial_t d_\varepsilon-Ld_\varepsilon\Big)\,dx\,dt+\int_{\Omega\times\R^+}\varepsilon\partial_t\eta\partial_td_\varepsilon+\nabla\eta\cdot \nabla d_\varepsilon\,dx\,dt\le0,
\end{equation}
for all nonnegative bounded test functions $\eta\in \widetilde H^1_0(\{d_\infty>\delta\}\cap(\Omega\times(0,T)))$ and all $T>0$.\\%, with $\eta\ge 0$.\\
Let us consider the following sets, for every $i=1,\dots,k$:
\begin{align*}
    &A_i^+:=\set{u_i>0, \, u_i>v_i}; \\
    &B_i^+:=\set{v_i>0, \, v_i>u_i}.
\end{align*}
In $A_i^+$, the geodesic distance is given by $d_\varepsilon=u_i-v_i+\sum_{j \ne i} v_j$. Thus, by \eqref{e:definition-class-epsappr-system}, we have
\begin{align*}
    (-\varepsilon\partial_{tt}+\partial_t-\Delta)d_\varepsilon&=(-\varepsilon\partial_{tt}+\partial_t-\Delta)(u_i-v_i+\sum_{j \ne i}v_j) \\
    & \le f_i(u_i)-f_i(v_i)+\sum_{j \ne i} f_j(v_j) \\
    & \le L(u_i-v_i)+L\sum_{j \ne i} v_j=Ld_\varepsilon,
\end{align*}
where in the last inequality, we used the Lipschitz continuity of $f_i$ and the fact that $f_i(0)=0$.\smallskip

\noindent Analogously, in $B_i^+$, we have $d_\varepsilon=v_i-u_i+\sum_{j \ne i} u_j$, and so
\begin{align*}
    (-\varepsilon\partial_{tt}+\partial_t-\Delta)d_\varepsilon&=(-\varepsilon\partial_{tt}+\partial_t-\Delta)(v_i-u_i+\sum_{j \ne i}u_j) \\
    & \le f_i(v_i)-f_i(u_i)+\sum_{j \ne i} f_j(u_j) \\
    & \le L(v_i-u_i)+L\sum_{j \ne i} u_j=Ld_\varepsilon.
\end{align*}
Now, consider a bounded function $\eta \in \widetilde H^1_0(\set{d_\varepsilon>\delta} \cap(\Omega\times(0,T)))$, $\eta \ge0$. We can write:
\begin{align*}
\eta&=\sum_{i=1}^k \eta_{A_i^+}+\sum_{i=1}^k \eta_{B_i^+},
\end{align*}
where 
$$\eta_{A_i^+}:=\frac{|u_i-v_i|+u_i-v_i}{2d_\varepsilon}\eta\qquad\text{and}\qquad \eta_{B_i^+}:=\frac{|u_i-v_i|-u_i+v_i}{2d_\varepsilon}\eta.$$
Since $\eta \in \widetilde H^1_0(\set{d_\varepsilon>\delta})$, we have that  $\eta_{A_i^+} \in \widetilde H^1_0(A_i^+ \cap \set{d_\varepsilon>\delta})$ and $\eta_{B_i^+} \in \widetilde H^1_0(B_i^+ \cap \set{d_\varepsilon>\delta})$, for every $i=1, \dots,k$. Furthermore, all these functions remain nonnegative: $ \eta_{A_i^+}\ge 0$ and $\eta_{B_i^+}\ge 0$ for every $i=1, \dots,k$. Thus, we get 
\begin{align*} %\label{e:diffin-of-eps-distance-weak-formulation}
\int_{\Omega\times\R^+} \Big(\eta_{A_i^+}\partial_t d_\varepsilon+\varepsilon\partial_t\eta_{A_i^+}\partial_td_\varepsilon+\nabla\eta_{A_i^+}\cdot \nabla d_\varepsilon\Big)\,dx\,dt&\le L\int_{\Omega\times\R^+} d_\varepsilon\eta_{A_i^+}\,dx\,dt,\\
\int_{\Omega\times\R^+} \Big(\eta_{B_i^+}\partial_t d_\varepsilon+\varepsilon\partial_t\eta_{B_i^+}\partial_td_\varepsilon+\nabla\eta_{B_i^+}\cdot \nabla d_\varepsilon\Big)\,dx\,dt&\le L\int_{\Omega\times\R^+} d_\varepsilon\eta_{B_i^+}\,dx\,dt.
\end{align*}
Now, summing these inequalities over $i$,
%By the arbitrariness of $\eta$ 
we obtain that $d_\varepsilon$ solves \eqref{diffin-of-eps-distance} in $\set{d_\varepsilon>\delta}$.
\medskip

\noindent{\bf Step 2.} 
We will now show that \begin{equation}\label{e:diffin-of-eps-distance-weak-formulation}
\int_{\Omega\times\R^+} \Phi(x,t)\Big(\partial_t d_\varepsilon-Ld_\varepsilon\Big)\,dx\,dt+\int_{\Omega\times\R^+}\varepsilon\partial_t\Phi\partial_td_\varepsilon+\nabla\Phi\cdot \nabla d_\varepsilon\,dx\,dt\le0,
\end{equation}
for all test functions $\Phi\in C^\infty_c(\Omega\times(0,+\infty))$ with $\Phi\ge 0$.\\
For every $\delta>0$ we define the following function:
\begin{equation*}
    \rho_\delta(s):=\begin{cases}
        \ 0 &\  \text{for} \, s\in [0,\delta], \\
        \frac{s-\delta}{\delta} &\  \text{for} \, s\in (\delta,2\delta), \\
        \ 1 &\  \text{for} \, s\in [2\delta,+\infty).
    \end{cases}
\end{equation*}
For every $\Phi \in C^\infty_c(\Omega \times \mathbb{R}^+$), with $\Phi \ge 0$, we consider the test function $\rho_\delta(d_\varepsilon)\Phi \in \widetilde H^1_0(\set{d_\varepsilon>\delta})$. Since this function is by construction nonnegative, we can use it as test function in \eqref{e:diffin-of-eps-distance-weak-formulation}:
\begin{equation*}
    \int_{\Omega \times \mathbb{R}^+} \varepsilon\partial_td_\varepsilon\partial_t(\Phi\rho_\delta(d_\varepsilon))+\partial_td_\varepsilon\Phi\rho_\delta(d_\varepsilon)+\nabla d_\varepsilon \cdot\nabla(\Phi \rho_\delta(d_\varepsilon))-Ld_\varepsilon\Phi \rho_\delta(d_\varepsilon) \, dxdt \le 0,
\end{equation*}
that is
\begin{align*}
    &\int_{\Omega \times \mathbb{R}^+} \varepsilon\partial_td_\varepsilon\partial_t\Phi\rho_\delta(d_\varepsilon)+\varepsilon|\partial_td_\varepsilon|^2\Phi\rho'_\delta(d_\varepsilon) \\
    & \qquad \qquad+\partial_td_\varepsilon\Phi\rho_\delta(d_\varepsilon)+\nabla d_\varepsilon \cdot\nabla\Phi \rho_\delta(d_\varepsilon)+|\nabla d_\varepsilon|^2\Phi \rho_\delta'(d_\varepsilon)-Ld_\varepsilon\Phi \rho_\delta(d_\varepsilon) \, dxdt \le 0,
\end{align*}
and because $\varepsilon|\partial_td_\varepsilon|^2\Phi\rho'_\delta(d_\varepsilon)\ge0$ and $|\nabla d_\varepsilon|^2\Phi \rho_\delta'(d_\varepsilon)\ge 0$, we obtain
\begin{equation*}
    \int_{\Omega \times \mathbb{R}^+} \varepsilon\partial_td_\varepsilon\partial_t\Phi\rho_\delta(d_\varepsilon)+\partial_td_\varepsilon\Phi\rho_\delta(d_\varepsilon)+\nabla d_\varepsilon \cdot\nabla\Phi \rho_\delta(d_\varepsilon)-Ld_\varepsilon\Phi \rho_\delta(d_\varepsilon) \, dxdt \le 0.
\end{equation*}
Passing to the limit for $\delta \to 0$, by the dominate convergence theorem we obtain
\begin{equation*}
    \int_{\Omega \times \mathbb{R}^+} \varepsilon\partial_td_\varepsilon\partial_t\Phi+\partial_td_\varepsilon\Phi+\nabla d_\varepsilon \cdot\nabla\Phi -Ld_\varepsilon\Phi  \, dxdt \le 0,
\end{equation*}
and by the arbitrariness of $\Phi$ we get the claim.
\end{proof}

\begin{lemma}[Subcaloricity of $d_\infty$] \label{e:subcaloricity-distance}
Let $\Omega$ be an open set of finite measure in $\R^d$, $d \ge 1$, and let $k \ge 1$ be a fixed integer.
    Let $u:=(u_1,\dots,u_k) \in\mathcal U_{seg}$ and $v:=(v_1, \dots, v_k)\in\mathcal U_{seg}$ be segregated functions, with $\mathcal U_{seg}$ as in \eqref{e:def-U-seg-senza-g-0-v-0}, that are weak solutions of \eqref{e:definition-class-S-system}, with $0 \le u_i,v_i \le 1$ for all $i=1,\dots,k$.
    Let $d_\infty:\Omega\times\R^+\to\R$ be the geodesic distance from $u$ to $v$ in $\Sigma_k$:
    \begin{equation*}
        d_\infty(x,t):=\sum_{i=1}^k |u_i(x,t)-v_i(x,t)|.
    \end{equation*}
    Then, $d_\infty$ solves, in sense of distributions in $\Omega \times \mathbb{R}^+$,
    \begin{equation} \label{subcaloricity-of-distance}
    \partial_t d_\infty -\Delta d_\infty-Ld_\infty \le 0,
    \end{equation}
    where $L$ is the Lipschitz constant of the functions $f_i$.
\end{lemma}
\begin{proof}
The proof is the same of \Cref{e:diffin-eps-distance}, taking $\varepsilon=0$.
\end{proof}

\begin{lemma}[Continuous dependence on initial data] \label{dip-con-in-dat}
Let $\Omega$ be an open set of finite measure in $\R^d$, $d \ge 1$, and let $k \ge 1$ be a fixed integer.
\begin{itemize}
\item For every fixed $\varepsilon \in (0,1)$, let $u_\varepsilon:=(u_{\varepsilon,1},\dots,u_{\varepsilon,k})$ and $v_\varepsilon:=(v_{\varepsilon,1}, \dots, v_{\varepsilon,k})$ be segregated functions,  $u_\varepsilon,v_\varepsilon\in\mathcal U_{seg}$ defined in \eqref{e:def-U-seg-senza-g-0-v-0}, that are weak solutions of \eqref{e:definition-class-epsappr-system}, with initial data respectively $u_\varepsilon (0)$ and $v_\varepsilon(0)$ and such that 
$$d_{\Sigma_k}(u_\eps(t),v_\eps(t))\in H^1_0(\Omega)\quad\text{for all}\quad t\ge 0.$$
\item  Let $u:=(u_1,\dots,u_k)\in\mathcal U_{seg}$ and $w:=(w_1, \dots, w_k)\in\mathcal U_{seg}$ be segregated functions, with $\mathcal U_{seg}$ defined in \eqref{e:def-U-seg-senza-g-0-v-0}, that are weak solutions of \eqref{e:definition-class-S-system}, with $0 \le u_i,w_i \le 1$ for all $i=1,\dots,k$, with initial data $u(0)$ and $w(0)$ such that 
$$d_{\Sigma_k}(u(t),w(t))\in H^1_0(\Omega)\quad\text{for all}\quad t\ge 0.$$
\end{itemize}
    Then, there exist $C_1,C_2>0$ independent of $\varepsilon$ such that:
    \begin{align}
    &\|v_\varepsilon(t)-u_\varepsilon(t)\|_{L^2(\Omega)^k} \le C_1\|v_\varepsilon(0)-u_\varepsilon(0)\|_{L^2(\Omega)^k}e^{-C_2t} \quad \forall t \ge0, \label{eps-dip-in-dat} \\
    &\|w(t)-u(t)\|_{L^2(\Omega)^k} \le C_1\|w(0)-u(0)\|_{L^2(\Omega)^k}e^{-C_2t} \quad \forall t \ge0. \label{par-dip-in-dat}
    \end{align}
    \end{lemma}
    \begin{proof}
We first prove \eqref{eps-dip-in-dat}.
For every fixed $\varepsilon \in (0,1)$, we consider the geodesic distance 
$$d_\varepsilon:=\sum_{i=1}^k|v_{\varepsilon,i}-u_{\varepsilon,i}|,$$
which solves \eqref{diffin-of-eps-distance}, thanks to \Cref{e:diffin-eps-distance}.
Testing \eqref{diffin-of-eps-distance} with $\eta(t)d_\varepsilon(x,t)$, where $\eta \in C^\infty_c(\mathbb{R}^+)$ is a nonnegative function, we obtain:
\begin{equation*}
        \int_{\Omega \times \mathbb{R}^+} \varepsilon\partial_td_\varepsilon\partial_t(\eta d_\varepsilon)+\eta d_\varepsilon\partial_t d_\varepsilon +|\nabla d_\varepsilon|^2 \eta-Ld_\varepsilon^2 \eta \, dxdt \le 0,
    \end{equation*}
    and because $\varepsilon|\partial_td_\varepsilon|^2\eta \ge 0$, using the Poincaré inequality we get: 
    \begin{equation*}
        \int_\mathbb{R^+} \frac{1}{2}(\eta+\varepsilon \eta')\frac{d}{dt}\|d_\varepsilon\|^2_{L^2(\Omega)}+\eta\left(\frac{1}{C(\Omega)^2}-L\right)\|d_\varepsilon\|^2_{L^2(\Omega)} \, dt \le 0,
    \end{equation*}
which implies that $\|d_\varepsilon(t)\|^2_{L^2(\Omega)}$ solves, in weak sense:
\begin{equation*}
    -\varepsilon\frac{d^2}{dt^2}\|d_\varepsilon(t)\|^2_{L^2(\Omega)}+\frac{d}{dt}\|d_\varepsilon(t)\|^2_{L^2(\Omega)}+2\left(\frac{1}{C(\Omega)^2}-L\right)\|d_\varepsilon(t)\|^2_{L^2(\Omega)} \le 0.
\end{equation*}
Let us consider the function 
$$z(t):=\|d_\varepsilon(0)\|^2_{L^2(\Omega)}e^{-\frac{4(\frac{1}{C(\Omega)^2}-L)}{1+\sqrt{1+8\eps(\frac{1}{C(\Omega)^2}-L)}}t},$$
which is a solution of
$$-\varepsilon z''+z'+2\left(\frac{1}{C(\Omega)^2}-L\right)z=0,$$
with $z(0)=\|d_\varepsilon(0)\|^2_{L^2(\Omega)}$ and $z(+\infty)=0$.
Let us consider the function 
$$Y(t):=\|d_\varepsilon(t)\|^2_{L^2(\Omega)}-z(t),$$
which solves in weak sense:
$$-\varepsilon Y''+Y'+2\left(\frac{1}{C(\Omega)^2}-L\right)Y\le0,$$
and is such that $Y(0)=0$.
Testing the previous differential inequality with $\eta(t)[Y(t)]_+$, where $\eta \in C^\infty_c(\mathbb{R}^+)$ is a nonnegative function, we obtain
$$\int_{\mathbb{R}^+}\varepsilon Y'(\eta[Y]_+)'+Y'\eta[Y]_++2\left(\frac{1}{C(\Omega)^2}-L\right)Y\eta[Y]_+ \, dt \le0,$$
which can be written as
$$\int_{\mathbb{R}^+}\frac{(\varepsilon \eta'+\eta)}{2}([Y]_+^2)'+\varepsilon \eta([Y]_+')^2+2\left(\frac{1}{C(\Omega)^2}-L\right)\eta([Y]_+)^2 \, dt \le0.$$
This implies the inequality
$$\int_{\mathbb{R}^+}\frac{(\varepsilon \eta'+\eta)}{2}([Y]_+^2)' \, dt \le0,$$
that we can write in the form
\begin{equation*}
        \int_\mathbb{R^+} \frac{1}{2}(\varepsilon e^\frac{t}{\varepsilon}\eta)'e^{-\frac{t}{\varepsilon}}([Y]_+^2)' \, dt \le 0.
    \end{equation*}
By the arbitrariness of $\eta$, we get that the function $e^{-\frac{t}{\varepsilon}}([Y(t)]_+^2)'$ is increasing in time, that is:
    \begin{equation*}
        e^{-\frac{T_1}{\varepsilon}}([Y(T_1)]_+^2)' \le e^{-\frac{T_2}{\varepsilon}}([Y(T_2)]_+^2)' \quad\text{for all} \quad T_1<T_2.
    \end{equation*}
    We observe that $[Y(t)]_+^2=0$ for every $t$. By contradiction, suppose that $[Y(t)]_+^2>0$ for some $t>0$. Since $[Y(0)]_+^2=0$, there exist a Lebesgue point $\bar{t}>0$ for $([Y]_+^2)'$, and $\delta_1,\delta_2>0$ such that
\begin{equation*}
    \begin{cases}
        ([Y(\bar{t})]_+^2)'=\delta_1 \\
        [Y(\bar{t})]_+^2=\delta_2.
    \end{cases}
\end{equation*}
By the monotonicity of $e^{-\frac{t}{\varepsilon}}([Y(t)]_+^2)'$, because $([Y(t)]_+^2)'>0$ we get:
    \begin{equation*}
        ([Y(\bar{t})]_+^2)' \le e^{-\frac{s-\bar{t}}{\varepsilon}}([Y(s)]_+^2)' \le ([Y(s)]_+^2)' \quad \forall s>\bar{t},
    \end{equation*}
    which implies that $[Y(t)]_+^2$ solves in $(\bar{t},+\infty)$:
    \begin{equation*}
    \begin{cases}
        ([Y(t)]_+^2)'\ge\delta_1, \\
        [Y(\bar{t})]_+^2=\delta_2.
    \end{cases}
\end{equation*}
Thus, $[Y(t)]_+^2 \to +\infty$ for $t \to +\infty$, which is a contradiction, because $[Y(t)]_+^2$ is bounded. \\
So we have shown that
$$\|d_\varepsilon(t)\|^2_{L^2(\Omega)}-z(t) \le 0 \quad \forall t\ge0,$$
that is, for all $t\ge 0$, we have 
\begin{align*}
\|d_\varepsilon(t)\|^2_{L^2(\Omega)}&\le z(t)=\|d_\varepsilon(0)\|^2_{L^2(\Omega)}e^{-\frac{4(\frac{1}{C(\Omega)^2}-L)}{1+\sqrt{1+8\varepsilon(\frac{1}{C(\Omega)^2}-L)}}t}\le \|d_\varepsilon(0)\|^2_{L^2(\Omega)}e^{-\frac{4(\frac{1}{C(\Omega)^2}-L)}{1+\sqrt{1+8(\frac{1}{C(\Omega)^2}-L)}}t}, 
\end{align*}
which implies \eqref{eps-dip-in-dat}. \medskip

Let us prove \eqref{par-dip-in-dat}. Let us consider the geodesic distance between $w$ and $u$
$$d_\infty:=\sum_{i=1}^k|w_i-u_i|,$$
which solves \eqref{subcaloricity-of-distance}, thanks to \Cref{e:subcaloricity-distance}.
Testing \eqref{subcaloricity-of-distance} with $\eta(t)d_\infty(x,t)$, where $\eta \in C^\infty_c(\mathbb{R}^+)$ is a nonnegative function, we obtain:
\begin{equation*}
        \int_{\Omega \times \mathbb{R}^+}  \eta d_\infty\partial_t d_\infty+|\nabla d_\infty|^2 \eta-Ld_\infty^2 \eta \, dxdt \le 0,
    \end{equation*}
    and using the Poincaré inequality we get: 
    \begin{equation*}
        \int_\mathbb{R^+} \frac{1}{2}\eta \frac{d}{dt}\|d_\infty\|^2_{L^2(\Omega)}+\eta\left(\frac{1}{C(\Omega)^2}-L\right)\|d_\infty\|^2_{L^2(\Omega)} \, dt \le 0,
    \end{equation*}
which implies that $\|d_\infty(t)\|^2_{L^2(\Omega)}$ solves, in weak sense:
\begin{equation*}
   \frac{d}{dt}\|d_\infty(t)\|^2_{L^2(\Omega)}+2\left(\frac{1}{C(\Omega)^2}-L\right)\|d_\infty(t)\|^2_{L^2(\Omega)} \le 0.
\end{equation*}
Let us consider the function 
$$h(t):=\|d_\infty(0)\|^2_{L^2(\Omega)}e^{-2(\frac{1}{C(\Omega)^2}-L)t},$$
which is solution of
$$h'+2\left(\frac{1}{C(\Omega)^2}-L\right)h=0.$$
Let us consider the function 
$$X(t):=\|d_\infty(t)\|^2_{L^2(\Omega)}-h(t),$$
which solves in weak sense the differential inequality
$$X'+2\left(\frac{1}{C(\Omega)^2}-L\right)X\le0,$$
with $X(0)=0$.
Let us test the above differential inequality with $\eta(t)[X(t)]_+$, where $\eta \in C^\infty_c(\mathbb{R}^+)$ is a nonnegative function, obtaining:
$$\int_{\mathbb{R}^+} X'\eta[X]_++2\left(\frac{1}{C(\Omega)^2}-L\right)X\eta[X]_+ \, dt \le0,$$
that is
$$\int_{\mathbb{R}^+}\frac{\eta}{2}([X]_+^2)'+2\left(\frac{1}{C(\Omega)^2}-L\right)\eta([X]_+)^2 \, dt \le0,$$
which implies that
$$\int_{\mathbb{R}^+}\frac{\eta}{2}([X]_+^2)' \, dt \le0,$$
that is that the function $[X(t)]_+$ is decreasing in time. Since $[X(0)]_+=0$, we get
$$X(t) \le 0 \quad \forall t \ge0.$$
So, we have shown that
$$\|d_\infty(t)\|^2_{L^2(\Omega)}-h(t) \le 0 \quad \forall t\ge0,$$
that is, for all $t\ge 0$, we have 
\begin{align*}
\|d_\infty(t)\|^2_{L^2(\Omega)}&\le h(t)=\|d_\infty(0)\|^2_{L^2(\Omega)}e^{-2(\frac{1}{C(\Omega)^2}-L)t},  
\end{align*}
which gives \eqref{par-dip-in-dat}.
\end{proof}

\begin{theorem}[Uniqueness of weak solutions to the elliptic regularized problem] \label{t:ell-reg-uniqueness}
Let $\Omega$ be an open set of finite measure in $\R^d$, $d \ge1$, $f_i$ be as in \Cref{subsub:notation-nonlinearity}, and $v_0$ be as in \Cref{subsub:notation-v_0-g_0}. For every fixed $\varepsilon \in (0,1)$, let $v_\varepsilon=(v_{\varepsilon,1}, \dots, v_{\varepsilon,k}) \in \mathcal{U}_{seg}$ be the limit function defined by \eqref{conv1audsertil} in  \Cref{teo3audsertil}. Then, $v_\varepsilon$ is the unique weak solution to the elliptic regularized system 
    \begin{equation} \label{eps-reg-system}
        \begin{cases}
            (-\varepsilon\partial_{tt}+\partial_t-\Delta)u_i \le f_i(u_i) \quad \text{in} \, \Omega \times \mathbb{R}^+,\quad i=1,\dots,k \\
            (-\varepsilon\partial_{tt}+\partial_t-\Delta)(u_i-\sum_{j \ne i} u_j) \ge f_i(u_i) -\sum_{j \ne i} f_j(u_j) \quad \text{in} \, \Omega \times \mathbb{R}^+,\quad i=1, \dots,k \\
            u_i(\cdot,0)=v_{0i} \quad \text{in} \, \quad \Omega, \quad i=1,\dots,k \\
            u_i(t)-v_{0i} \in H^1_0(\Omega) \quad \forall t>0, \quad i=1,\dots,k \\
            u_iu_j=0 \quad \text{a.e. in} \, \Omega \times \mathbb{R}^+ \quad \forall i \ne j \\
            0 \le u_i \le 1 \quad \text{in} \, \Omega \times \mathbb{R}^+, \quad i=1, \dots,k.
        \end{cases}
    \end{equation}
\end{theorem}
\begin{proof}
    The proof is a direct consequence of \eqref{eps-dip-in-dat} of \Cref{dip-con-in-dat}: for every fixed $\varepsilon \in (0,1)$, let us suppose, by contradiction, that there exist two solutions $u_\varepsilon=(u_{\varepsilon,1},\dots,u_{\varepsilon,k})$ and $v_\varepsilon=(v_{\varepsilon,1}, \dots, v_{\varepsilon,k})$ of \eqref{eps-reg-system}. Since $u_\varepsilon$ and $v_\varepsilon$ have the same initial and boundary datum $v_0$, by \eqref{eps-dip-in-dat}, we get
    $$\|v_\varepsilon(t)-u_\varepsilon(t)\|_{L^2(\Omega)^k} \le 0 \quad \forall t \ge0,$$
    which implies the claim.
\end{proof}

\begin{theorem}[Uniqueness of weak solutions to the parabolic problem] \label{t:parabolic-uniqueness}
Let $\Omega$ be an open set of finite measure in $\R^d$, $d \ge1$, $f_i$ be as in \Cref{subsub:notation-nonlinearity}, and $v_0$ be as in \Cref{subsub:notation-v_0-g_0}.  Let $w=(w_1, \dots, w_k) \in \mathcal{U}_{seg}$ be the limit function defined by \eqref{conv2audsertil} in  \Cref{teo3audsertil}. Then, $w$ is the unique weak solution to the parabolic system 
    \begin{equation} \label{parabolic-system}
        \begin{cases}
            (\partial_t-\Delta)u_i \le f_i(u_i) \quad \text{in} \, \Omega \times \mathbb{R}^+,\quad i=1,\dots,k \\
            (\partial_t-\Delta)(u_i-\sum_{j \ne i} u_j) \ge f_i(u_i) -\sum_{j \ne i} f_j(u_j) \quad \text{in} \, \Omega \times \mathbb{R}^+,\quad i=1, \dots,k \\
            u_i(\cdot,0)=v_{0i} \quad \text{in} \, \quad \Omega, \quad i=1,\dots,k \\
            u_i(t)-v_{0i} \in H^1_0(\Omega) \quad \forall t>0, \quad i=1,\dots,k \\
            u_iu_j=0 \quad \text{a.e. in} \, \Omega \times \mathbb{R}^+ \quad \forall i \ne j \\
            0 \le u_i \le 1 \quad \text{in} \, \Omega \times \mathbb{R}^+, \quad i=1, \dots,k.
        \end{cases}
    \end{equation}
\end{theorem}
\begin{proof}
    The proof is a direct consequence of \eqref{par-dip-in-dat} of \Cref{dip-con-in-dat}: let us suppose, by contradiction, that there exist two solutions $u=(u_{1},\dots,u_{k})$ and $w=(w_{1}, \dots, w_{k})$ of \eqref{parabolic-system}. Since $u$ and $w$ have the same initial and boundary datum $v_0$, by \eqref{par-dip-in-dat}, we get
    $$\|w(t)-u(t)\|_{L^2(\Omega)^k} \le 0 \quad \forall t \ge0,$$
    which implies the claim.
    \end{proof}
    
\begin{theorem}[Uniqueness of weak solutions to the elliptic problem] \label{t:ell-barv-uniqueness}
Let $\Omega$ be an open set of finite measure in $\R^d$, $d \ge 1$, $f_i$ be as in \Cref{subsub:notation-nonlinearity}, and $v_0$ be as in \Cref{subsub:notation-v_0-g_0}. Then, there is a unique solution $\bar v=(\bar v_1,\dots,\bar v_k)\in (H^1(\Omega))^k$ to the elliptic system
\begin{equation} \label{elliptic-system}
    \begin{cases}
            -\Delta u_i \le f_i(u_i) \quad \text{in} \, \Omega,\quad i=1,\dots,k \\
            -\Delta(u_i-\sum_{j \ne i} u_j) \ge f_i(u_i) -\sum_{j \ne i} f_j(u_j) \quad \text{in} \, \Omega,\quad i=1, \dots,k \\
            u_i-v_{0i} \in H^1_0(\Omega), \quad i=1,\dots,k \\
            u_iu_j=0 \quad \text{a.e. in} \, \Omega \quad \forall i \ne j \\
            0 \le u_i \le 1 \quad \text{in} \, \Omega, \quad i=1, \dots,k.
        \end{cases}
\end{equation}
Moreover, the solution $\bar v$ is the unique solution of the variational problem \eqref{e:variational-problem-per-v-bar}.
\end{theorem}
\begin{proof}
The proof is a direct consequence of \eqref{par-dip-in-dat} of \Cref{dip-con-in-dat}: Let us suppose, by contradiction, that there exist two functions $\bar{u}=(\bar{u}_1,\dots,\bar{u}_k)$ and $\bar{v}=(\bar{v}_1,\dots,\bar{v}_k)$ solutions of \eqref{elliptic-system}.
The functions $\bar{u}$ and $\bar{v}$ are also stationary solutions of \eqref{e:definition-class-S-system}, and so, by \eqref{par-dip-in-dat}:
$$\|\bar{v}-\bar{u}\|_{L^2(\Omega)^k} \le C_1\|\bar{v}-\bar{u}\|_{L^2(\Omega)^k}e^{-C_2t} \quad \forall t \ge0,$$
and passing to the limit for $t \to +\infty$ we get the claim.
\end{proof}

\begin{theorem}[Asymptotic behavior and uniform rate of convergence of $v_\varepsilon$ and $w$] \label{t:convvepsL2wH1}
Let $\Omega$ be an open set of finite measure in $\R^d$, $d \ge 1$, $k\ge 1$ be an integer, $f_i$ be as in \Cref{subsub:notation-nonlinearity}, and $v_0$ be as in \Cref{subsub:notation-v_0-g_0}. Let $\bar v\in \mathcal{U}_{seg}^{ell}(v_0)$ be the minimizer of $\mathcal J_\infty$ defined in \eqref{e:defintion-of-J-infty}; for every fixed $\varepsilon \in (0,1)$ let $v_\varepsilon=(v_{\varepsilon,1}, \dots, v_{\varepsilon,k})$ be the solution of \eqref{eps-reg-system}, and let $w=(w_1, \dots, w_k) \in \mathcal{U}_{seg}$ be the solution of \eqref{parabolic-system}.
Then, there exist two constants $\tilde{C}_1 \ge 0$, $\tilde{C}_2>0$, independent of $\varepsilon$, such that
\begin{align}
&\|v_\varepsilon(t)-\bar{v}\|_{L^2(\Omega)^k} \le \tilde{C}_1e^{-\tilde{C}_2t} \quad \forall t \ge 0, \label{eps-decay-l2} \\
&\|w(t)-\bar{v}\|_{L^2(\Omega)^k} \le \tilde{C}_1e^{-\tilde{C}_2t} \quad \forall t \ge 0. \label{par-decay-l2}
\end{align}
Moreover, for all $i=1,\dots,k$, it holds
\begin{equation}
w_i(t) \rightharpoonup \bar{v}_i \quad \text{weakly in} \, H^1(\Omega),
\end{equation}
as $t\to+\infty$.
\end{theorem}
\begin{proof}
The estimates \eqref{eps-decay-l2} and \eqref{par-decay-l2} are a direct consequence of \eqref{eps-dip-in-dat} and \eqref{par-dip-in-dat} of \Cref{dip-con-in-dat}, since $\bar{v}$ is a stationary solution of \eqref{e:definition-class-epsappr-system} and \eqref{e:definition-class-S-system}, and $v_\varepsilon$ and $w$ have the initial datum $v_0$.
Finally, the weak $H^1$ convergence of $w(t)$ is a consequence of \Cref{corstimew}.
\end{proof}

\section{Asymptotic decay for the time derivative}\label{s:epiperimetric}

In this section we prove that the time derivatives of the solution $w$ and the solutions $v_\varepsilon$ of the elliptic regularization scheme decay exponentially; see the estimates \eqref{e:decay-time-derivative-v-epsilon} and \eqref{e:decay-time-derivative-w} in \Cref{t:exponential-decay-time-derivative} below. We do this under the additional assumption that the Lipschitz norms of the right-hand sides $f_i$ are all bounded by the same constant $L$, which is such that $L<\frac{1}{2C(\Omega)^2}$. Furthermore, we notice that our estimates on the time derivatives of $v_\eps$ are uniform in $\eps$. The main theorem in this section is the following.

\begin{theorem}[Exponential decay for $\partial_t v_\varepsilon$ and $\partial_t w$] \label{t:exponential-decay-time-derivative}
Let $\Omega$ be an open set of finite measure in $\R^d$, $d\ge 1$. Let $F:\R^k\to\R$ be the function defined in \eqref{e:definition-of-the-function-F} and suppose that the functions $F_i:\R\to\R$, $i=1,\dots,k$, in \eqref{ipF} satisfy the additional assumption 
$${\rm Lip}_{[0,1]}(F'_i) < \frac{1}{2C(\Omega)^2}\quad\text{for all}\quad i=1,\dots, k,$$
where $C(\Omega)$ is the Poincaré constant from \eqref{e:Poincare-generale}. For every $\eps>0$, let $v_\eps\in\mathcal U_{seg}\cap L^\infty(\Omega\times(0,+\infty))^k$ be a minimizer of the functional $\mathcal F_\eps$ with nonlinearity $F$ and boundary datum $v_0:=(v_{01}, \dots, v_{0k}) \in \big(H^1(\Omega)\big)^k$ satisfying \eqref{e:condition-on-v_0-between-0-and-1} and \eqref{e:condition-on-v_0-segregation}. Let $w\in \mathcal U_{seg}\cap L^\infty(\Omega\times(0,+\infty))^k$ be the limit function from \eqref{conv2audsertil}. Then, there exist  constants $\tilde{C}_1 \ge 0$ and $\tilde{C}_2>0$ such that, for every $\varepsilon \in (0,1)$ and for every $T_1 \ge 0$: 
\begin{align}
&\int_{T_1}^{+\infty} \|\partial_t v_\varepsilon(t)\|_{L^2(\Omega)} \, dt \le \tilde{C}_1e^{-\tilde{C}_2 T_1}, \label{e:decay-time-derivative-v-epsilon}\\
&\int_{T_1}^{+\infty} \|\partial_t w(t)\|_{L^2(\Omega)} \, dt \le \tilde{C}_1e^{-\tilde{C}_2 T_1}.\label{e:decay-time-derivative-w}
\end{align}
In particular, taking $T_1=0$, we have that $\partial_t v_\varepsilon, \partial_t w \in L^1(\mathbb{R}^+,L^2(\Omega))$ uniformly in $\varepsilon$.
\end{theorem}

\begin{remark}
We want to remark that the estimate on the time derivative shown in \Cref{t:exponential-decay-time-derivative} is stronger than the $L^2$-exponential decay from \Cref{t:convvepsL2wH1}. Indeed, for every function $u \in H^1((0,T),L^2(\Omega))$, we have 
$$\|u(t)-u(s)\|_{L^2(\Omega)} \le \int_s^t \|\partial_t u(\sigma)\|_{L^2(\Omega)} \, d\sigma \quad \forall 0 \le s \le t \le T.$$
In particular, if we have the estimate 
$$\int_{t}^{+\infty} \|\partial_t u(\sigma)\|_{L^2(\Omega)} \, d\sigma \le \tilde{C}_1e^{-\tilde{C}_2 t}\quad\text{for all}\quad t\ge 0,$$
then:
\begin{itemize}
\item $(u(n))_{n\in\N}$ is a Cauchy sequence in $L^2(\Omega)$;
\item if $\bar u\in L^2(\Omega)$ is the (strong) limit of $u(n)$, as $n\to+\infty$, then we also have that
$$\lim_{t\to+\infty}u(t)=\bar u,$$
and 
$$\|u(t)-\bar u\|_{L^2(\Omega)} \le \int_t^{+\infty} \|\partial_t u(\sigma)\|_{L^2(\Omega)}\, d\sigma \le \tilde{C}_1e^{-\tilde{C}_2 t}.$$
\end{itemize}
Thus, taking $u=w$ and $u=v_\eps$, we get that the estimates \eqref{e:decay-time-derivative-v-epsilon} and \eqref{e:decay-time-derivative-w} from \Cref{t:exponential-decay-time-derivative} imply the estimates \eqref{eps-decay-l2} and \eqref{par-decay-l2} from \Cref{t:convvepsL2wH1}.
\end{remark}
To prove \Cref{t:exponential-decay-time-derivative} we proceed as follows: 
\begin{itemize}
\item In \Cref{sub:asymptotic-part-1-monotonicity-formula}, we introduce a rescaled energy $W_\varepsilon$, defined in \eqref{e:definition-of-W-eps}, and we find a monotonicity formula for $W_\varepsilon$ (\Cref{l:monfor}), that is \eqref{e:weiss-formula}.\medskip
\item In \Cref{sub:asymptotic-part-2-distance-estimate}, we prove a quantitative estimate (\Cref{l:distance-estimate}) for the distance, from a function $v_0$ to the minimizer $\bar v$ of the elliptic problem, in the energies of $v_0$ and $\bar v$; this estimate is essential for the proof of an epiperimetric inequality for $W_\eps$.\medskip
\item In \Cref{sub:asymptotic-part-3-epiperimetric-inequality}, we prove a family of epiperimetric inequalities for the energies $W_\eps$ (\Cref{l:epiperimetric-inequality}). A key feature of this family of epiperimetric inequalities is that the constants controlling the improvement of the monotonicity formula can be controlled uniformly in $\eps$ (see \eqref{e:epiperimetric-inequality}). This allows to obtain energy bounds, which are uniform in $\eps$.\medskip
\item Finally, in \Cref{sub:asymptotic-part-4-exponential-decay}, we use the family of uniform epiperimetric inequalities from \Cref{l:epiperimetric-inequality} to prove the exponential decay in \Cref{t:exponential-decay-time-derivative}.
\end{itemize}

\subsection{Rescaled energy and monotonicity formula}\label{sub:asymptotic-part-1-monotonicity-formula}
For every fixed $\varepsilon \in (0,1)$ and $T>0$, we consider the following rescaled (time-dependent) energy
\begin{equation}\label{e:definition-of-W-eps}
W_{\varepsilon}(T,v):=e^{\frac{T}{\varepsilon}}\int_T^{+\infty} \int_\Omega \frac{e^{-\frac{t}{\varepsilon}}}{\varepsilon} \Big\{ \varepsilon |\partial_t v|^2 + |\nabla v|^2 -2F(v)  \Big\} \, dxdt.
\end{equation}
We notice that, if $v_\varepsilon$ is a minimizer of the functional $\mathcal F_\eps$ from \eqref{e:definition-of-F-eps} in the class $\mathcal U_{seg}(v_0)$ defined in \eqref{e:def-U-seg-con-g-0-v-0}, then it is also a minimizer for $W_{\varepsilon}(T,v)$, for every $T>0$ in the class 
\begin{align*}
\mathcal{U}_{seg}(\varepsilon,T):=& \Big\{v:[T,+\infty) \to [0,1]^k\ :\  v \in \bigcap_{t\in(T,+\infty)} H^1(\Omega \times (T,t))^k, \quad \\
& v\in \mathcal U_{seg}, \quad v(T)=v_\varepsilon(T), \quad v(t)-v_0 \in H^1_0(\Omega)^k \,\text{for a.e.} \, t>T \, \Big\}.
\end{align*}
We first show that, for every fixed $\varepsilon \in (0,1)$, there holds a monotonicity formula for $W_\varepsilon$.

\begin{lemma}[Monotonicity formula] \label{l:monfor}
Let $\Omega$ be an open set of finite measure in $\R^d$ and
$$v=(v_{1},\dots,v_{k})\in \mathcal U,$$ 
where $\mathcal U$ is defined in \eqref{e:def-U}.
Then, for every fixed $\varepsilon \in (0,1)$, we have
\begin{equation}\label{e:weiss-formula}
\partial_T W_\varepsilon(T,v)= \frac{1}{\varepsilon}\big(W_\varepsilon(T,v)-W_\varepsilon(T,v_T)\big)-\|\partial_t v(T)\|^2_{L^2(\Omega)},
\end{equation}
where
$$v_T:=\begin{cases} 
v \quad \text{in} \,\, [0,T] \\
v(T) \quad \text{in} \,\, (T,+\infty).
\end{cases}
$$
In particular, if $v_\eps$ is a minimizer of $\mathcal F_\eps$ in the class $\mathcal U_{seg}$ defined in \eqref{e:def-U-seg-senza-g-0-v-0}, then the function $T\mapsto W_\varepsilon(T,v_\varepsilon)$ is non-increasing in $T$.
\end{lemma}
\begin{proof}
The proof is a straightforward differentiation in the $T$ variable. Indeed, we have 
\begin{align*}
\partial_T \Big[W_\varepsilon(T,v)\Big]&= \partial_T \Bigg[e^{\frac{T}{\varepsilon}}\int_T^{+\infty} \int_\Omega \frac{e^{-\frac{t}{\varepsilon}}}{\varepsilon} \big\{ \varepsilon |\partial_t v|^2 + |\nabla v|^2 -2F(v)  \big\} \, dxdt\Bigg] \\
&= \frac{1}{\varepsilon}W_\varepsilon(T;v) +e^{\frac{T}{\varepsilon}}\Bigg(-\frac{e^{\frac{-T}{\varepsilon}}}{\varepsilon} \int_\Omega \varepsilon |\partial_t v(T)|^2 +|\nabla v(T)|^2-2F(v(T)) \, dx \Bigg) \\
&=\frac{1}{\varepsilon}W_\varepsilon(T;v) -\|\partial_t v(T)\|^2_{L^2(\Omega)} -\frac{1}{\varepsilon} \int_\Omega |\nabla v(T)|^2-2F(v(T)) \, dx \\
&=\frac{1}{\varepsilon}\big(W_\varepsilon(T,v)-W_\varepsilon(T,v_T)\big)-\|\partial_t v(T)\|^2_{L^2(\Omega)},
\end{align*}
which concludes the proof of \eqref{e:weiss-formula}. Finally, if $v_\eps$ is a minimizer, then by testing the minimality of $v_\eps$ with $v_T$, we get that $W_\eps(T,v_\eps)\le W_\eps(T,v_T)$, and so $\partial_TW_\eps(T,v_\eps)\le 0$, which proves that the function $T\mapsto W_\eps(T,v_\eps)$ is non-increasing.
\end{proof}

\subsection{Quantitative distance estimate}\label{sub:asymptotic-part-2-distance-estimate}

Let $J_\infty:(H^1(\Omega))^k\to\R$ be the functional defined in \eqref{e:defintion-of-J-infty}. In the next proposition, given a segregated function $v_0$ we prove a quantitative estimate on the geodesic distance $d_{\Sigma_k}(\bar v,v_0)$ in terms of the energy gap $\mathcal J_\infty(v_0)-\mathcal J_\infty(\bar v)$, where $\bar v$ is the segregated minimizer of $\mathcal J_\infty$ in $\Omega$ with boundary values $v_0$.

\begin{prop}[Quantitative distance estimate]\label{l:distance-estimate}
Let $\Omega$ be an open set of finite measure in $\R^d$ and $k\in\N$. Let $F:\R^k\to\R$ be of the form \eqref{e:definition-of-the-function-F}
for functions $F_i:\R\to\R$ with $F_i\in C^{1,1}$; set $f_i:=F_i'$ and we assume that 
$$F_i=f_i\equiv 0\quad\text{on}\quad (-\infty,0].$$ 
Given $v_0\in \mathcal U_{seg}^{ell}$, with $\mathcal U_{seg}^{ell}$ as in \eqref{e:def-U-ell-seg}, consider the space  $\mathcal U_{seg}^{ell}(v_0)$ defined in \eqref{e:def-U-ell-seg-v_0} and the solution $\bar v=(\bar{v}_1, \dots, \bar{v}_k)\in \mathcal U_{seg}^{ell}(v_0)$ of the variational problem
\begin{equation*}
\min\Big\{\mathcal J_\infty(v)=\int_\Omega |\nabla v|^2-2F(v) \, dx\ :\ v \in \mathcal U^{ell}_{seg}(v_0)\Big\}.
\end{equation*}
Let $C(\Omega)$ be the Poincaré constant on $\Omega$. 
Then, for every $0\le L < \frac{1}{C(\Omega)^2}$, the following holds: if
$${\rm Lip}_{[0,1]}(f_i)={\rm Lip}_{[0,1]}(F'_i)\le L\quad\text{for all}\quad i=1,\dots,k,$$
then we have
\begin{equation}\label{e:distance-estimate}
\int_\Omega d_{\Sigma_k}(v_0,\bar{v})^2 \, dx \le \frac{C(\Omega)^2}{1-LC(\Omega)^2} \Big(\mathcal J_\infty(v_0)-\mathcal J_\infty(\bar v)\Big),
\end{equation}
where $d_{\Sigma_k}:\Sigma_k\times\Sigma_k\to[0,+\infty)$ is the distance function from \eqref{d-distance}.
\end{prop}
\begin{remark}[Quantitative estimate and uniqueness]
The quantitative estimate \Cref{l:distance-estimate} clearly implies the uniqueness of the minimizer $\bar v$ of the variational problem \eqref{e:variational-problem-per-v-bar}, so it also provides an alternative proof of the last statement of \Cref{t:ell-barv-uniqueness}. 
\end{remark}
\begin{proof}[\bf Proof of \Cref{l:distance-estimate}]
Without loss of generality we can assume that $\Omega$ is connected, otherwise it is sufficient to argue separately on each connected component of $\Omega$. The regularity theory for solutions of the elliptic problem (\Cref{t:regularity-variationa-solutions})  implies that we have the following dichotomy: \begin{enumerate}[\rm(A)]
\item $\bar v\equiv 0$ on $\Omega$;
\item $\bar v\not\equiv 0$ on $\Omega$ and satisfies the conditions from point (ii) of \Cref{t:regularity-variationa-solutions}.
\end{enumerate}
We first prove \Cref{l:distance-estimate} in case (A). When $\bar v=0$ we have that $v_0\equiv 0$ on $\partial\Omega$, so the Poincaré inequality gives 
$$
\int_\Omega v_{0i}^2 \, dx \le C(\Omega)^2 \int_\Omega |\nabla v_{0i}|^2 \, dx,
$$
for all $i=1,\dots,k$. Now, by rearranging the terms, we have 
\begin{align*}
\int_\Omega v_{0i}^2 \, dx&\le \frac{C(\Omega)^2}{1-LC(\Omega)^2}\Big(\int_\Omega |\nabla v_{0i}|^2-L\int_\Omega  v_{0i}^2\Big),
\end{align*}
and since 
$$|F_i(v_{0i})|\le \frac{L}{2}v_{0i}^2\quad\text{for all}\quad i=1,\dots,k,$$
we get 
\begin{align*}
\int_\Omega v_{0i}^2 \, dx&\le \frac{C(\Omega)^2}{1-LC(\Omega)^2}\Big(\int_\Omega |\nabla v_{0i}|^2-2\int_\Omega  F_i(v_{0i})\Big).
\end{align*}
Now, summing over $i=1,\dots,k$, we get precisely \eqref{e:distance-estimate}.\medskip

\noindent We now proceed with the proof of \Cref{l:distance-estimate} in case (B). Since $d_{\Sigma_k}(v_0,\bar{v})\in H^1_0(\Omega)$, the Poincaré inequality gives
\begin{equation}\label{e:comutations0-poincare-for-the-distance}
\int_\Omega d_{\Sigma_k}(v_0,\bar{v})^2 \, dx \le C(\Omega)^2 \int_\Omega |\nabla d_{\Sigma_k}(v_0,\bar{v})|^2 \, dx 
\end{equation}
We have
\begin{align}
 \notag \int_\Omega |\nabla d_{\Sigma_k}(v_0,\bar{v})|^2 \, dx
& \notag =\sum_{i=1}^k \int_{\Omega \cap \set{\bar{v}_i>0}} |\nabla(\bar{v}_i-v_{0i}+ \sum_{j \ne i} v_{0j})|^2 \, dx +\int_{\Omega\cap\{\bar v=0\}} |\nabla v_{0}|^2\, dx.
\end{align}
We next rewrite the term of the right-hand side by using the pointwise identity 
$$|a-b|^2=-|a|^2+|b|^2-2a\cdot (b-a).$$ 
This gives
\begin{align}
 \notag \int_\Omega |\nabla d_{\Sigma_k}(v_0,\bar{v})|^2 \, dx& \notag =\sum_{i=1}^k \int_{\Omega \cap \set{\bar{v}_i>0}} -|\nabla \bar{v}_i|^2+|\nabla(v_{0i}- \sum_{j \ne i} v_{0j})|^2 \, dx +\int_{\Omega\cap\{\bar v=0\}} |\nabla v_{0}|^2\, dx\\
& \notag \qquad -2\sum_{i=1}^k \int_{\Omega \cap \set{\bar{v}_i>0}} \nabla \bar{v}_i \cdot \nabla\Big(v_{0i}- \sum_{j \ne i} v_{0j}- \bar{v}_i\Big) \, dx \\
%& =\mathcal J_\infty(v_0)-\mathcal J_\infty(\bar v)
&=\int_{\Omega}\Big(|\nabla v_0|^2-|\nabla \bar v|^2\Big)
- 2\sum_{i=1}^k \int_{\Omega \cap \set{\bar{v}_i>0}} \nabla \bar{v}_i \cdot \nabla\Big(v_{0i}- \sum_{j \ne i} v_{0j}- \bar{v}_i\Big). \label{e:computations2}
\end{align}
Now, since $\bar{v}$ is a minimizer of $\mathcal J_\infty$, we have the following inequalities that hold in distributional sense in $\Omega$ (see \Cref{t:regularity-variationa-solutions})
\begin{equation}
\begin{cases}
-\Delta \bar{v}_i \le f_i(\bar v_i) \quad \forall \, i=1,\dots,k, \\
-\Delta(\bar{v}_i-\sum_{j \ne i} \bar{v}_j) \ge f_i(\bar{v}_i)-\sum_{j \ne i} f_j(\bar{v}_j) \quad \forall \, i=1, \dots,k,
\end{cases}
\end{equation}
where as usual we set $f_i=F_i'$.
Thus, integrating by parts on each of the domains $\{\bar v_i>0\}$, and using that $v_{0}=\bar{v}$ on $\partial\Omega$, we get 
\begin{equation}\label{e:decomposition-in-E-b-E-int}- \sum_{i=1}^k \int_{\Omega \cap \set{\bar{v}_i>0}} \nabla \bar{v}_i \cdot \nabla(v_{0i}- \sum_{j \ne i} v_{0j}- \bar{v}_i) \, dx=\mathcal E_{int}+\mathcal E_b,
\end{equation}
where 
\begin{align}
\mathcal E_{int}&:= \sum_{i=1}^k \int_{\Omega \cap \set{\bar{v}_i>0}} f_i(\bar{v_i})(-v_{0i}+ \sum_{j \ne i} v_{0j}+ \bar{v}_i) \, dx \notag,\\
\mathcal E_b&:=- \sum_{i=1}^k \int_{\Omega\cap \partial \set{\bar{v}_i>0}} \partial_{\nu_i}\bar{v}_i(v_{0i}-\sum_{j \ne i} v_{0j}) \, d\sigma\notag,
\end{align}
$\nu_i$ being the normal to $\partial\Omega_i$ pointing outwards $\Omega_i$. Thus, \eqref{e:computations2} can be written in terms of $\mathcal E_b$ and $\mathcal E_{int}$ as follows:
\begin{equation}\label{e:gradient-distance-estimate-E-b-E-int}
\int_\Omega |\nabla d_{\Sigma_k}(v_0,\bar{v})|^2 \, dx\le \int_{\Omega}\Big(|\nabla v_0|^2-|\nabla \bar v|^2\Big)+2\Big(\mathcal E_{int}+\mathcal E_b\Big) 
\end{equation}
We next estimate the boundary term $\mathcal E_b$ and the interior term $\mathcal E_{int}$.\medskip

\noindent{\bf Estimate on $\mathcal E_b$.} 
Since the boundaries $\Omega\cap\partial\{\bar v_i>0\}$ are smooth outside a closed set of Hausdorff dimension $d-2$, and since  $\nu_i=-\nu_j$ on the interface $\Omega\cap\partial\set{\bar{v}_i>0}\cap\partial \set{\bar{v}_j>0}$, we get that
\begin{align}
\mathcal E_b&=- \sum_{i=1}^k \int_{\Omega\cap \partial \set{\bar{v}_i>0}} \partial_{\nu_i}\bar{v}_i(v_{0i}-\sum_{j \ne i} v_{0j}) \, d\sigma\notag\\
&=\sum_{i \ne j} \int_{\partial \set{\bar{v}_i>0} \cap \partial \set{\bar{v}_j>0}} |\nabla \bar{v}_i|(-2 \sum_{m \ne i,j} v_{0m}) \, d\sigma \le 0.\medskip \label{e:computationsE_b}
\end{align}

\noindent{\bf Estimate on $\mathcal E_{int}$.}  Estimate on $\mathcal E_{int}$. For the interior term we have: 
\begin{align}
\mathcal E_{int}&= \sum_{i=1}^k \int_{\Omega \cap \set{\bar{v}_i>0}} f_i(\bar v_i)(-v_{0i}+ \sum_{j \ne i} v_{0j}+ \bar{v}_i) \, dx \notag\\
& =\sum_{i=1}^k \int_{\Omega \cap \set{\bar{v}_i>0} \cap \set{v_{0}=0}} f_i(\bar{v}_i)\bar{v}_i \, dx\notag\\
&\qquad +\sum_{i=1}^k \int_{\Omega \cap \set{\bar{v}_i>0} \cap \set{v_{0i}>0}} f_i(\bar{v}_i)(\bar{v}_i -v_{0i}) \, dx\notag\\
&\qquad\qquad+\sum_{i=1}^k\sum_{j\ne i} \int_{\Omega \cap \set{\bar{v}_i>0} \cap \set{v_{0j}>0}} f_i(\bar v_i)(v_{0j}+ \bar{v}_i) \, dx\label{e:E-int-decomposition}.
\end{align}
In order to estimate $f_i(\bar{v}_i)(\bar{v}_i -v_{0i})$, we notice that for every point $x\in\{v_{0i}>0\}\cap\{\bar v_i>0\}$ there is some $\xi_i=\xi_i(x)>0$ between $v_{0i}(x)$ and $\bar{v}_i(x)$ such that
\begin{equation*}
F_i(v_{0i})=F_i(\bar{v}_i)+f_i(\bar{v}_i)(v_{0i}-\bar{v}_i)+\frac{f'_i(\xi_i)}{2}(v_{0i}-\bar{v}_i)^2.
\end{equation*}
Thus, by rearranging the terms and by using the Lipschitz continuity of $f_i$, we get the estimate 
\begin{align}
f_i(\bar{v}_i)(\bar{v}_i-v_{0i})&=F_i(\bar{v}_i)-F_i(v_{0i})+\frac{f'_i(\xi_i)}{2}(v_{0i}-\bar{v}_i)^2\notag\\
&\le F_i(\bar{v}_i)-F_i(v_{0i})+\frac{L}{2}(v_{0i}-\bar{v}_i)^2.\label{e:E-int-estimate-1}
\end{align}
In order to estimate the term $f_i(\bar{v}_i)\bar{v}_i$ we notice that  for every $x\in\{\bar v_i>0\}\cap\{v_0=0\}$, there is some $\xi_i=\xi_i(x)$ between $0$ and $f_i(\bar{v}_i(x))\bar{v}_i(x)$ such that
$$0=F_i(0)=F_i(\bar{v}_i)-f_i(\bar{v}_i)\bar{v}_i+\frac{f'_i(\xi_i)}{2}(\bar{v}_i)^2,$$
which implies 
\begin{align}
f_i(\bar{v}_i)\bar{v}_i&=F_i(\bar{v}_i)-F_i(0)+\frac{f'_i(\xi_i)}{2}(\bar{v}_i)^2\notag\\
&\le F_i(\bar{v}_i)+\frac{L}{2}(\bar{v}_i)^2\notag\\
&=F_i(\bar{v}_i)-F_i(v_{i0})+\frac{L}{2}(\bar{v}_i)^2.\label{e:E-int-estimate-2}
\end{align}
Finally, in order to estimate $f_i(\bar v_i)(v_{0j}+ \bar{v}_i)$ on $\set{\bar{v}_i>0} \cap \set{v_{0j}>0}$, we expand the energy as 
$$F_i(-v_{0j})=F_i(\bar{v}_i)-f_i(\bar v_i)(v_{0j}+ \bar{v}_i)+\frac{f'_i(\xi_i)}{2}(v_{0j}+ \bar{v}_i)^2.$$
Since $F_i\equiv 0$ on $(-\infty,0]$, we get that
\begin{align}
f_i(\bar v_i)(v_{0j}+ \bar{v}_i)&=F_i(\bar{v}_i)+\frac{f'_i(\xi_i)}{2}(v_{0j}+ \bar{v}_i)^2\notag\\
&\le F_i(\bar{v}_i)+\frac{L}{2}(v_{0j}+ \bar{v}_i)^2\notag\\
&=F_i(\bar{v}_i)-F_i(v_{0i})+\frac{L}{2}(v_{0j}+ \bar{v}_i)^2,\label{e:E-int-estimate-3}
\end{align}
where the last equality follows from the fact that $v_{i0}=0$ on $\set{\bar{v}_i>0} \cap \set{v_{0j}>0}$.

Plugging the estimates \eqref{e:E-int-estimate-1}, \eqref{e:E-int-estimate-2} and \eqref{e:E-int-estimate-3} in the decomposition \eqref{e:E-int-decomposition} of $\mathcal E_{int}$, we get 
\begin{align*}
\mathcal E_{int}&\le \sum_{i=1}^k\sum_{j\ne i} \int_{\Omega \cap \set{\bar{v}_i>0} \cap \set{v_{0j}>0}} \Big(F_i(\bar{v}_i)-F_i(v_{0i})+\frac{L}{2}(v_{0j}+ \bar{v}_i)^2\Big) \, dx\notag\\
&\qquad +\sum_{i=1}^k \int_{\Omega \cap \set{\bar{v}_i>0} \cap \set{v_{0i}>0}} \Big(F_i(\bar{v}_i)-F_i(v_{0i})+\frac{L}{2}(v_{0i}-\bar{v}_i)^2\Big) \, dx\notag\\
&\qquad\qquad +\sum_{i=1}^k \int_{\Omega \cap \set{\bar{v}_i>0} \cap \set{v_{0}=0}} \Big(F_i(\bar{v}_i)-F_i(v_{0i})+\frac{L}{2}(\bar{v}_i)^2\Big) \, dx\\
&\le \sum_{i=1}^k\int_{\Omega \cap \set{\bar{v}_i>0}}\Big(F_i(\bar{v}_i)-F_i(v_{0i})+\frac{L}{2}d_{\Sigma_k}(\bar v,v_0)^2\Big).
\end{align*}
Using the definition of $F$, we get
\begin{align}
\mathcal E_{int} \le \int_\Omega  F(\bar{v})-F(v_0) \, dx +\frac{L}{2}\int_\Omega d_{\Sigma_k}(v_0,\bar{v})^2 \, dx. \label{e:computationsE_int}
\end{align}
Using the estimates \eqref{e:computationsE_b} and \eqref{e:computationsE_int} in \eqref{e:gradient-distance-estimate-E-b-E-int} we obtain
\begin{align}
\int_\Omega |\nabla d_{\Sigma_k}(v_0,\bar{v})|^2 \, dx &\le %\Big(\mathcal J_\infty(v_0)-\mathcal J_\infty(\bar{v})\Big)
\int_{\Omega}\Big(|\nabla v_0|^2-|\nabla \bar v|^2\Big)+2\int_\Omega \Big(F(\bar{v})-F(v_0)\Big) \, dx+ L\int_\Omega d_{\Sigma_k}(v_0,\bar{v})^2 \, dx\notag\\
 &= \Big(\mathcal J_\infty(v_0)-\mathcal J_\infty(\bar{v})\Big)+ L\int_\Omega d_{\Sigma_k}(v_0,\bar{v})^2 \, dx.
\label{computations4}
\end{align}
Now, applying the Poincaré inequality in \eqref{computations4},
\begin{equation*}
    \int_\Omega d_{\Sigma_k}(v_0,\bar{v})^2 \, dx \le \mathcal C(\Omega)^2(J_\infty(v_0)-\mathcal J(\bar{v})) +LC(\Omega)^2\int_\Omega d_{\Sigma_k}(v_0,\bar{v})^2 \, dx,
\end{equation*}
and considering that $L < \frac{1}{C(\Omega)^2}$, we can rearrange the terms as follows
\begin{equation*} 
\int_\Omega d_{\Sigma_k}(v_0,\bar{v})^2 \, dx \le \frac{C(\Omega)^2}{1-LC(\Omega)^2} (\mathcal J_\infty(v_0)-\mathcal J_\infty(\bar{v})),
\end{equation*}
which concludes the proof.
\end{proof}

\subsection{Epiperimetric inequality}\label{sub:asymptotic-part-3-epiperimetric-inequality}

In this section we prove a family of epiperimetric inequalities for the energies $W_\eps$. Our main result is the following:

\begin{lemma}[Epiperimetric inequality] \label{l:epiperimetric-inequality}
Let $\Omega$ be an open set of finite measure in $\R^d$, $d\ge 1$ and $k\in\N$. Let $C(\Omega)$ be the Poincaré constant on $\Omega$. 
Then, for every $0\le L < \frac{1}{2C(\Omega)^2}$, there is a constant $c$ depending on $C(\Omega)$, $d$, $k$, $L$ such that the following holds.
Let $\bar v=(\bar{v}_1, \dots, \bar{v}_k)$  be the minimizer of the functional $\mathcal J_\infty$ in $\mathcal U_{seg}^{ell}(v_0)$. Let the nonlinearity $F$ be of the form 
$$F(v)=\sum_{i=1}^k F_i(v_i)\quad\text{for}\quad v=(v_1,\dots,v_k)\in\R^k,$$
for functions $F_i:\R\to\R$ satisfying \eqref{ipF}, and 
$${\rm Lip}_{[0,1]}(f_i)={\rm Lip}_{[0,1]}(F'_i)\le L\quad\text{for all}\quad i=1,\dots,k,$$
and let
\begin{equation}
\ds\Theta:= \int_\Omega |\nabla \bar{v}|^2-2F(\bar v) \, dx =\min\Big\{\int_\Omega |\nabla v|^2-2F(v) \, dx\ :\ v \in U^{ell}_{seg}(v_0)\Big\}.
\end{equation}
Then, for every initial datum $v_0=(v_{01}, \dots, v_{0k})\in \mathcal U_{seg}^{ell}$ and for every $\eps\in(0,1)$, it holds
\begin{equation}\label{e:epiperimetric-inequality}
W_\varepsilon(0,v_0)-\Theta \ge \big(1+ c \varepsilon\big)\big(W_\varepsilon(0,v_\varepsilon)-\Theta\big),
\end{equation}
where $v_\eps$ is the minimizer of $\mathcal F_\eps$ in $\mathcal U_{seg}(v_0)$.
\end{lemma}
\begin{proof}
We divide the proof in several parts.\medskip

\noindent{\it Part 1. Decomposition of the energy and definition of the competitor.} We set
\begin{equation*}
\Theta_1:= \int_\Omega |\nabla \bar{v}|^2 \, dx\qquad \text{and}\qquad \Theta_2:= \int_\Omega -2F(\bar{v}) \, dx,
\end{equation*}
so that $\Theta=\Theta_1+\Theta_2$. Moreover, for any $v\in \mathcal U_{seg}(v_0)$, we decompose the energy $W_\eps$ as 
\begin{align}
& \tilde{W}_\varepsilon(0,v):= \sum_{i=1}^k \tilde{W}^i_\varepsilon(0,v):= \sum_{i=1}^k \int_0^{+\infty} \frac{e^{-\frac{t}{\varepsilon}}}{\varepsilon} \int_\Omega \varepsilon |\partial_t v_i|^2+ |\nabla v_i|^2 \, dxdt, \\
& J_\varepsilon(0,v):= \sum_{i=1}^k J^i_\varepsilon(0,v):= \sum_{i=1}^k \int_0^{+\infty} \frac{e^{-\frac{t}{\varepsilon}}}{\varepsilon} \int_\Omega -2F_i(v_i) \, dxdt,
\end{align}
so that 
$$W_\varepsilon(0,v)=\tilde{W}_\varepsilon(0,v)+J_\varepsilon(0,v).$$
We will prove an epiperimetric inequality for $W_\eps$ by testing the optimality of $v_\eps$ with a competitor 
$$z(t,x):=(z_1(t,x), \dots, z_n(t,x))\in U_{seg}(v_0)$$ 
of the following form
\begin{equation} \label{d-competitor}
z_i(t,x):=\Big[ (1-\eta(t))(v_{0i}(x)- \sum_{j \ne i} v_{0j}(x))+ \eta(t)(\bar{v}_i(x) -\sum_{j \ne i} \bar{v}_j(x)) \Big]_+,
\end{equation}
for every $i=1, \dots, k$, where $\eta:\mathbb{R}^+ \to [0,1]$ is a differentiable function such that $\eta(0)=0$ and $\eta(+\infty)=1$, that will be chosen later.\medskip

\noindent{\it Part 2. Estimate of $\tilde W_\eps(0,z)$.}
Since $\bar v$ and $v_0$ do not depend on the time variable $t$, we have
\begin{equation*}
\tilde W_\varepsilon(0,v_0)-\Theta= \int_\Omega |\nabla v_0|^2-|\nabla \bar{v}|^2 \, dx = \int_\Omega \sum_{i=1}^k |\nabla v_{0i}(x)|^2 -|\nabla \bar{v}_i(x)|^2 \, dx.
\end{equation*}
We next compute $\tilde W_\varepsilon(0,z)$. Setting 
$$\tilde W^i_\varepsilon(0,z):=\int_0^{+\infty} \frac{e^{-\frac{t}{\varepsilon}}}{\varepsilon} \int_\Omega \varepsilon |\partial_t z_i|^2+ |\nabla z_i|^2 \, dxdt,$$ 
we have that
\begin{equation*}
\tilde W_\varepsilon(0,z)=\int_0^{+\infty} \frac{e^{-\frac{t}{\varepsilon}}}{\varepsilon} \int_\Omega \sum_{i=1}^k \varepsilon |\partial_t z_i|^2+ |\nabla z_i|^2 \, dxdt= \sum_{i=1}^k \tilde W^i_\varepsilon(0,z).
\end{equation*}
We will next decompose the energy $\tilde W_\eps^i$ on the following sets, defined for every $i,j=1, \dots, k$:
\begin{align}
&A_i:= \set{v_{0i}>0, \bar{v}_i>0};  \label{d-set1} \\
&B_{ij}:= \set{v_{0i}>0, \bar{v}_j>0} \quad \text{for } \, j \ne i;  \label{d-set2} \\
&C_{ji}:= \set{v_{0j}>0, \bar{v}_i>0} \quad \text{for } \, j \ne i;  \label{d-set3} \\
&D_i:= \set{v_{0i}>0, \bar{v}=0};  \label{d-set4} \\
&E_i:= \set{v_0=0, \bar{v}_i>0}, \label{d-set5}
\end{align}
and we notice that
\begin{equation} \label{d-eqcompetitor}
z_i=
\begin{cases}
(1-\eta)v_{0i}+ \eta \bar{v}_i \quad \text{in} \, A_i, \\
((1-\eta)v_{0i}-\eta \bar{v}_j)\chi_{\set{\eta \le \frac{v_{0i}}{v_{0i}+\bar{v}_j}}} \quad \text{in } \, B_{ij}, \\
(-(1-\eta)v_{0j}+\eta \bar{v}_i)\chi_{\set{\eta \ge \frac{v_{0j}}{v_{0j}+\bar{v}_i}}} \quad \text{in } \, C_{ji}, \\
(1-\eta)v_{0i} \quad \text{in} \, D_i, \\
\eta \bar{v}_i \quad \text{in} \, E_i, \\
0 \quad \text{otherwise}.
\end{cases}
\end{equation}
Since $\eta$ does not depend on $x$ and since $v_0$ and $\bar v$ do not depend on $t$, we get
\begin{align}
\notag \tilde W^i_\varepsilon(0,z)&= \int_0^{+\infty} \frac{e^{-\frac{t}{\varepsilon}}}{\varepsilon} \int_\Omega \varepsilon |\partial_t z_i|^2+ |\nabla z_i|^2 \, dxdt \\
& \notag =\int_0^{+\infty} \frac{e^{-\frac{t}{\varepsilon}}}{\varepsilon} \int_{A_i} \varepsilon |-\eta'v_{0i}+\eta' \bar{v}_i|^2+ |(1-\eta)\nabla v_{0i}+\eta \nabla \bar{v}_i|^2 \, dxdt \\
& \notag + \sum_{j \ne i} \int_0^{+\infty} \frac{e^{-\frac{t}{\varepsilon}}}{\varepsilon} \int_{B_{ij}} (\varepsilon |-\eta'v_{0i}-\eta' \bar{v}_j|^2+ |(1-\eta)\nabla v_{0i}-\eta \nabla \bar{v}_j|^2)\chi_{\set{\eta \le \frac{v_{0i}}{v_{0i}+\bar{v}_j}}} \, dxdt \\
& \notag +\sum_{j \ne i} \int_0^{+\infty} \frac{e^{-\frac{t}{\varepsilon}}}{\varepsilon} \int_{C_{ji}} (\varepsilon |\eta'v_{0j}+\eta'\bar{v}_i|^2+ |-(1-\eta)\nabla v_{0j}+\eta \nabla \bar{v}_i|^2)\chi_{\set{\eta \ge \frac{v_{0j}}{v_{0j}+\bar{v}_i}}} \, dxdt \\
& \notag + \int_0^{+\infty} \frac{e^{-\frac{t}{\varepsilon}}}{\varepsilon} \int_{D_i} \varepsilon |-\eta'v_{0i}|^2+ |(1-\eta)\nabla v_{0i}|^2 \, dxdt  \\
& \notag +\int_0^{+\infty} \frac{e^{-\frac{t}{\varepsilon}}}{\varepsilon} \int_{E_i} \varepsilon |\eta' \bar{v}_i|^2+ |\eta \nabla \bar{v}_i|^2 \, dxdt
\end{align}
from which we deduce that 
\begin{align}
\notag \tilde W^i_\varepsilon(0,z)& \notag \le \int_0^{+\infty} \frac{e^{-\frac{t}{\varepsilon}}}{\varepsilon} \int_{A_i} \varepsilon |-\eta'v_{0i}+\eta' \bar{v}_i|^2+ (1-\eta)|\nabla v_{0i}|^2+\eta |\nabla \bar{v}_i|^2 \, dxdt \\
& \notag+ \sum_{j \ne i} \int_0^{+\infty} \frac{e^{-\frac{t}{\varepsilon}}}{\varepsilon} \int_{B_{ij}} (\varepsilon |-\eta'v_{0i}-\eta' \bar{v}_j|^2+ (1-\eta)|\nabla v_{0i}|^2+\eta |\nabla \bar{v}_j|^2)\chi_{\set{\eta \le \frac{v_{0i}}{v_{0i}+\bar{v}_j}}} \, dxdt \\
& \notag +\sum_{j \ne i} \int_0^{+\infty} \frac{e^{-\frac{t}{\varepsilon}}}{\varepsilon} \int_{C_{ji}} (\varepsilon |\eta'v_{0j}+\eta'\bar{v}_i|^2+ (1-\eta)|\nabla v_{0j}|^2+\eta |\nabla \bar{v}_i|^2)\chi_{\set{\eta \ge \frac{v_{0j}}{v_{0j}+\bar{v}_i}}} \, dxdt \\
& \notag+ \int_0^{+\infty} \frac{e^{-\frac{t}{\varepsilon}}}{\varepsilon} \int_{D_i} \varepsilon |-\eta'v_{0i}|^2+ |(1-\eta)\nabla v_{0i}|^2 \, dxdt\\
& +\int_0^{+\infty} \frac{e^{-\frac{t}{\varepsilon}}}{\varepsilon} \int_{E_i} \varepsilon |\eta' \bar{v}_i|^2+ |\eta \nabla \bar{v}_i|^2 \, dxdt. \label{computations1}
\end{align}

Summing over $i=1,\dots,k$, we obtain:
\begin{align}
\tilde W_\varepsilon(0,z) -\Theta &\le \int_0^{+\infty} e^{-\frac{t}{\varepsilon}}(\eta')^2 \, dt \int_\Omega d_{\Sigma_k}(v_0,\bar{v})^2 \, dx\notag\\
&\qquad +(\tilde W_\varepsilon(0,v_0)-\Theta)\int_0^{+\infty} \frac{e^{-\frac{t}{\varepsilon}}}{\varepsilon}(1-\eta) \, dt.\label{e:epiperimetric-estimate-1}
\end{align}

\noindent{\it Part 3. Estimate of $J_\eps$.} We recall that the energy $F$ is of the form
$$F(v)=\sum_{i=1}^kF_i(v_i)\quad\text{for all}\quad v=(v_1,\dots,v_k).$$
For each $i=1,\dots,k$ we decompose $F_i(z_i)$ as
\begin{align*}
F_i(z_i)&=F_i(z_i)\chi_{A_i}+\sum_{j\neq i}F_i(z_i)\chi_{B_{ij}}+\sum_{j\neq i}F_i(z_i)\chi_{C_{ji}}+F_i(z_i)\chi_{D_i}+F_i(z_i)\chi_{E_i}\\
&=F_i(z_i\chi_{A_i})+\sum_{j\neq i}F_i(z_i\chi_{B_{ij}})+\sum_{j\neq i}F_i(z_i\chi_{C_{ji}})+F_i(z_i\chi_{D_i})+F_i(z_i\chi_{E_i}),
\end{align*}
where $A_i, B_{ij}, C_{ji}, D_i, E_i$ are defined as in the equations \eqref{d-set1}, \eqref{d-set2}, \eqref{d-set3}, \eqref{d-set4}, \eqref{d-set5} above, and where for the second equality we used that $F_i(0)=0$. 
Let $L$ be an upper bound for the Lipschitz constants of all the derivatives $f_i:=F_i':\R\to\R$ for $i=1, \dots, k$. We now estimate $F_i(z_i)$ in each of the sets $A_i, B_{ij}, C_{ji}, D_i, E_i$ :
\begin{enumerate}
\item[(F.1)]\label{item:F.1} Suppose that $z_i\in A_i\cup D_i\cup E_i$. Then, using \eqref{appendix11}, we have
\begin{align*}
-F_i(z_i)&=-2F_i((1-\eta)v_{0i}+ \eta \bar{v}_i) \\
&=-2(1-\eta)F_i(v_{0i}) -2\eta F_i(\bar{v}_i) \\
&\qquad+ \bigl( -2F_i((1-\eta)v_{0i}+\eta \bar{v}_i) +2(1-\eta)F_i(v_{0i}) +2\eta F_i(\bar{v}_i) \bigr) \\
& \le -2(1-\eta)F_i(v_{0i}) -2\eta F_i(\bar{v}_i)+ L \eta(1-\eta)(v_{0i}-\bar{v}_i)^2.
\end{align*}
\item[(F.2)]\label{item:F.2} Suppose that $z_i\in B_{ij}$. Then, by \eqref{appendix12}, we have 
\begin{align*}
-F_i(z_i)&=-2F_i((1-\eta)v_{0i}- \eta \bar{v}_j) \chi_{\set{\eta \le \frac{v_{0i}}{v_{0i}+\bar{v}_j}}} \\
&=-2(1-\eta)F_i(v_{0i})\chi_{\set{\eta \le \frac{v_{0i}}{v_{0i}+\bar{v}_j}}} -2\eta F_j(\bar{v}_j)\chi_{\set{\eta \le \frac{v_{0i}}{v_{0i}+\bar{v}_j}}} \\
&\qquad+ \bigl( -2F_i((1-\eta)v_{0i}-\eta \bar{v}_j) +2(1-\eta)F_i(v_{0i}) +2\eta F_j(\bar{v}_j) \bigr)\chi_{\set{\eta \le \frac{v_{0i}}{v_{0i}+\bar{v}_j}}} \\
& \le -2(1-\eta)F_i(v_{0i})\chi_{\set{\eta \le \frac{v_{0i}}{v_{0i}+\bar{v}_j}}} -2\eta F_j(\bar{v}_j)\chi_{\set{\eta \le \frac{v_{0i}}{v_{0i}+\bar{v}_j}}} \\
&\qquad+ L \eta(1-\eta)(v_{0i}+\bar{v}_j)^2\chi_{\set{\eta \le \frac{v_{0i}}{v_{0i}+\bar{v}_j}}}.
\end{align*}
\item[(F.3)]\label{item:F.3} Suppose that $z_i\in C_{ji}$. Then, by using \eqref{appendix12}, we obtain
\begin{align*}
-F_i(z_i)&=-2F_i(-(1-\eta)v_{0j}+ \eta \bar{v}_i) \chi_{\set{\eta \ge \frac{v_{0j}}{v_{0j}+\bar{v}_i}}} \\
&=-2(1-\eta)F_j(v_{0j})\chi_{\set{\eta \ge \frac{v_{0j}}{v_{0j}+\bar{v}_i}}} -2\eta F_i(\bar{v}_i)\chi_{\set{\eta \ge \frac{v_{0j}}{v_{0j}+\bar{v}_i}}} \\
&\qquad+ \bigl( -2F_j(-(1-\eta)v_{0j}+\eta \bar{v}_i) +2(1-\eta)F_j(v_{0j}) +2\eta F_i(\bar{v}_i) \bigr)\chi_{\set{\eta \ge \frac{v_{0j}}{v_{0j}+\bar{v}_i}}} \\
& \le -2(1-\eta)F_j(v_{0j})\chi_{\set{\eta \ge \frac{v_{0j}}{v_{0j}+\bar{v}_i}}} -2\eta F_i(\bar{v}_i)\chi_{\set{\eta \ge \frac{v_{0j}}{v_{0j}+\bar{v}_i}}} \\
&\qquad+ L \eta(1-\eta)(v_{0j}+\bar{v}_i)^2\chi_{\set{\eta \ge \frac{v_{0j}}{v_{0j}+\bar{v}_i}}}.
\end{align*}
\end{enumerate}
Considering \eqref{d-eqcompetitor}, with the same technique of \eqref{computations1} and summing on $i$ we get:
\begin{align} 
J_\varepsilon(0,z)-\Theta_2 &\le \int_0^{+\infty} \frac{e^{-\frac{t}{\varepsilon}}}{\varepsilon}(1-\eta) \, dt\,\big(J_\varepsilon(0,v_0)-\Theta_2\big)\notag\\
&\qquad +\int_0^{+\infty} \frac{e^{-\frac{t}{\varepsilon}}}{\varepsilon}L\eta(1-\eta) \, dt \int_\Omega d_{\Sigma_k}(v_0,\bar{v})^2 \, dx.\label{e:epiperimetric-estimate-2}
\end{align}

\noindent{\it Part 4. Conclusion.}
Summing \eqref{e:epiperimetric-estimate-1} and \eqref{e:epiperimetric-estimate-2}, we obtain
\begin{align} 
W_\varepsilon(0,z)-\Theta &\le \int_0^{+\infty} \frac{e^{-\frac{t}{\varepsilon}}}{\varepsilon}\Bigl(\varepsilon(\eta')^2+L\eta(1-\eta)\Bigr) \, dt \int_\Omega d_{\Sigma_k}(v_0,\bar{v})^2 \, dx\notag\\
&\qquad+ \int_0^{+\infty} \frac{e^{-\frac{t}{\varepsilon}}}{\varepsilon}(1-\eta) \, dt\,\big(W_\varepsilon(0,v_0)-\Theta\big).\label{dd-fin}
\end{align}
Setting 
\begin{equation}\label{e:distance-estimate-constant-C}
C:=\frac{C(\Omega)^2}{1-LC(\Omega)^2},
\end{equation}
 and applying \Cref{l:distance-estimate} we get
\begin{align*}
\int_\Omega d_{\Sigma_k}(v_0,\bar{v})^2 \, dx &\le C \Big(\mathcal J_\infty(v_0)-\mathcal J_\infty(\bar v)\Big)\\
&= C \Big(W_\varepsilon(0,v_0)-W_\varepsilon(0,\bar v)\Big)= C \Big(W_\varepsilon(0,v_0)-\Theta\Big),
\end{align*}
where we used that $W_\eps(0,v)=\mathcal J_\infty(v)$ for functions $v$ depending only on $x$.
Thus, \eqref{dd-fin} gives
\begin{align*} 
W_\varepsilon(0,z)-\Theta 
&\le \int_0^{+\infty} \frac{e^{-\frac{t}{\varepsilon}}}{\varepsilon}\Bigl(C\varepsilon(\eta')^2+CL\eta(1-\eta)+(1-\eta)\Bigr) \, dt \Big(W_\varepsilon(0,v_0)-\Theta\Big).
\end{align*}
Now we have to choose suitably the function $\eta$. We consider a parameter $\lambda>0$ and we take 
\begin{equation}
\eta(t):=1-e^{-\lambda t}.
\end{equation}
We want to find a value $\alpha>1$ such that
\begin{equation} \label{computations5}
    CL\eta(1-\eta)+(1-\eta) \le 1-\frac{\eta}{\alpha},
\end{equation}
and this is true if
\begin{equation*}
    (CL-1)\eta +1 \le 1-\frac{\eta}{\alpha},
\end{equation*}
and because $\eta>0$ for every $t$, this is true if and only if
\begin{equation*}
    CL\le \frac{\alpha-1}{\alpha}.
\end{equation*}
Substituting $C$ with its expression \eqref{e:distance-estimate-constant-C}, the last inequality can be written as 
\begin{equation*}
    L \le \frac{\alpha-1}{(2\alpha-1)C(\Omega)^2},
\end{equation*}
and taking $L<\frac{1}{2C(\Omega)^2}$ there is always an $\alpha>1$ which satisfies \eqref{computations5}.
So we obtain that there exists $\alpha>1$ such that
\begin{align*} 
W_\varepsilon(0,z)-\Theta 
&\le \int_0^{+\infty} \frac{e^{-\frac{t}{\varepsilon}}}{\varepsilon}\Bigl(C\varepsilon(\eta')^2+(1-\frac{\eta}{\alpha})\Bigr) \, dt \Big(W_\varepsilon(0,v_0)-\Theta\Big).
\end{align*}
With our choice of $\eta$ we have 
\begin{align*}
\int_0^{+\infty} e^{-\frac{t}{\varepsilon}}(\eta')^2 \, dt=\frac{\lambda^2 \varepsilon}{1+2\lambda \varepsilon}\qquad\text{and}\qquad \int_0^{+\infty} \frac{e^{-\frac{t}{\varepsilon}}}{\varepsilon}(1-\frac{\eta}{\alpha}) \, dt=(1-\frac{1}{\alpha})+\frac{1}{\alpha(1+\lambda \varepsilon)}.
\end{align*}
So we obtain:
\begin{align*}
    W_\varepsilon(0,z)-\Theta &\le \Big(\frac{C\lambda^2 \varepsilon}{1+2\lambda \varepsilon}+(1-\frac{1}{\alpha})+\frac{1}{\alpha(1+\lambda \varepsilon)}\Big)(W_\varepsilon(0,v_0)-\Theta)\\
    & \le \frac{\alpha(1+\lambda \varepsilon)+\alpha C \lambda^2\varepsilon-\lambda\varepsilon }{\alpha(1+\lambda \varepsilon)}(W_\varepsilon(0,v_0)-\Theta).
\end{align*}
Combining this with the optimality of $v_\eps$
$$W_\varepsilon(0,v_0)-\Theta\le W_\varepsilon(0,z)-\Theta,$$
we get 
\begin{equation*}
    W_\varepsilon(0,v_0)-\Theta \ge \Big(1+\varepsilon \frac{\lambda-\alpha C\lambda^2}{\alpha(1+\lambda \varepsilon)+\alpha C\lambda^2\varepsilon-\lambda\varepsilon}\Big)(W_\varepsilon(0,v_\varepsilon)-\Theta).
\end{equation*}
Taking $\lambda=\frac{1}{2\alpha C}$ we obtain:
\begin{equation*}
    W_\varepsilon(0,v_0)-\Theta \ge\Big(1+\frac{\varepsilon}{4\alpha^2C+2\alpha-1}\Big)(W_\varepsilon(0,v_\varepsilon)-\Theta),
\end{equation*}
which concludes the proof. 
\end{proof}

\subsection{Uniform exponential decay of the time derivatives}\label{sub:asymptotic-part-4-exponential-decay}

In this section we use the uniform epiperimetric inequalities from \Cref{l:epiperimetric-inequality} to obtain the exponential decay of the time derivative in \Cref{t:exponential-decay-time-derivative}.

\begin{proof}[\bf Proof of \Cref{t:exponential-decay-time-derivative}]
Let $v_\eps$ be the minimizer of $\mathcal F_\eps$. For every $T>0$ we denote by $v_{\eps,T}$ the function $v_\eps(x,t)$ evaluated at time $t=T$. We know that $v_{\eps,T}\in \mathcal U_{seg}^{ell}$ for almost-every $T\in(0,+\infty)$. Thanks to the epiperimetric inequality \eqref{l:epiperimetric-inequality} we have  
\begin{equation*}
W_\varepsilon(T,v_{\eps,T})-\Theta \ge(1+ c\varepsilon )(W_\varepsilon(T,v_\varepsilon)-\Theta),
\end{equation*}
hence
\begin{equation*}
\frac{1}{\varepsilon}\big(W_\varepsilon(T,v_\varepsilon)-W_\varepsilon(T,v_{\eps,T})\big) \le -c\big(W_\varepsilon(T,v_\varepsilon)-\Theta\big),
\end{equation*}
where $c$ is the constant from \Cref{l:epiperimetric-inequality}.

By the monotonicity formula (\Cref{l:monfor}) and by the fact that $\Theta$ is a constant,   
we find that
\begin{equation}\label{e:weiss-after-epi}
\partial_T\big(W_\varepsilon(T,v_\varepsilon)-\Theta\big) \le -c\big(W_\varepsilon(T,v_\varepsilon)-\Theta\big)-||\partial_t v_\varepsilon(T)||^2_{L^2(\Omega)}.
\end{equation}
We set $Y(T):=W_\varepsilon(T,v_\varepsilon)-\Theta$. Then,
\begin{equation*}
W_\varepsilon(0,v_0)-W_\varepsilon(0,\bar{v}) =W_\varepsilon(0,v_0)-\Theta = Y(0)\ge 0.
\end{equation*}
Using again the monotonicity of the energy $W_\eps$, we get 
\begin{equation*}
0\le Y(0) \le Y(s) \quad \forall \, s \ge 0.
\end{equation*}
By the fact that $Y' \le -cY$, we have that
\begin{equation}\label{e:exponential-decay-Weiss}
Y(T)\le Y(0)e^{-cT}\quad\text{for every}\quad T\ge0.
\end{equation}
Now, in terms of $Y$, \eqref{e:weiss-after-epi} reads as 
\begin{equation*}
Y'(T)\le -cY(T)-\|\partial_t v_\varepsilon(T)\|^2_{L^2(\Omega)},
\end{equation*}
or equivalently
\begin{equation*}
e^{cT}\|\partial_t v_\varepsilon(T)\|^2_{L^2(\Omega)}\le -\partial_T(e^{cT}Y(T)),
\end{equation*}
Integrating between $T_2 \ge T_1 \ge 0$, we get
\begin{equation*}
\int_{T_1}^{T_2} e^{ct}\|\partial_t v_\varepsilon(t)\|^2_{L^2(\Omega)} \, dt \le Y(T_1)e^{cT_1}-Y(T_2)e^{cT_2}\le Y(T_1)e^{cT_1}\le Y(0).
\end{equation*}
In particular, using the estimate \eqref{stimave3}, for every $T_2 \ge T_1 \ge 0$ we have that:
\begin{align*}
\int_{T_1}^{T_2} \|\partial_t v_\varepsilon(t)\|_{L^2(\Omega)} \, dt &= \int_{T_1}^{T_2} \frac{e^{\frac{1}{2}ct}}{e^{\frac{1}{2}ct}}\|\partial_t v_\varepsilon(t)\|_{L^2(\Omega)} \, dt  \\
& \le \left(\int_{T_1}^{T_2} e^{ct}\|\partial_t v_\varepsilon(t)\|^2_{L^2(\Omega)} \, dt\right)^\frac{1}{2}\left(\int_{T_1}^{T_2} e^{-ct} \, dt\right)^\frac{1}{2}  \\
& \le Y(0)^\frac{1}{2}\left(\int_{T_1}^{T_2} e^{-ct} \, dt\right)^\frac{1}{2}  \\
& = \left(\frac{Y(0)}{c}\right)^\frac{1}{2}\left(e^{-cT_1} -e^{-cT_2}\right)^\frac{1}{2}.
\end{align*}
By the weak convergence of $v_\eps$ to $w$ (see \Cref{teo3audsertil}), it is also true that:
\begin{equation*}
\int_{T_1}^{T_2} \|\partial_t w(t)\|_{L^2(\Omega)} \, dt \le \left(\frac{Y(0)}{c}\right)^\frac{1}{2}\left(e^{-cT_1} -e^{-cT_2}\right)^\frac{1}{2}.
\end{equation*}
Taking $T_2=+\infty$, we have that
\begin{align*}
&\int_{T_1}^{+\infty} \|\partial_t v_\varepsilon(t)\|_{L^2(\Omega)} \, dt \le \left(\frac{Y(0)}{c}\right)^\frac{1}{2} e^{-\frac{c}{2}T_1}, \\
&\int_{T_1}^{+\infty} \|\partial_t w(t)\|_{L^2(\Omega)} \, dt \le \left(\frac{Y(0)}{c}\right)^\frac{1}{2}e^{-\frac{c}{2}T_1}.
\end{align*}
Finally, setting 
$$\tilde{C}_1:=\left(\frac{Y(0)}{c}\right)^\frac{1}{2}\qquad\text{and}\qquad\tilde{C}_2:=\frac{c}{2},$$ 
which are two constants independent on $\varepsilon$, we get the estimates \eqref{e:decay-time-derivative-v-epsilon} and \eqref{e:decay-time-derivative-w} in \Cref{t:exponential-decay-time-derivative}.
\end{proof}

\section{$L^\infty$ asymptotic decay}
In this section we prove that the elliptic regularized functions $v_\varepsilon$, and the function $w$ converge asymptotically to the function $\bar{v}$ in $L^\infty(\Omega)^k$ with an exponential decay rate (see \Cref{t:linf-est-ell-reg} for $v_\eps$ and \Cref{t:linf-est-par} for $w$).
We obtain these results as a consequence of classical De Giorgi $L^2$-$L^\infty$ estimates at infinity.

\begin{theorem}[$L^\infty$-exponential decay for the elliptic regularized functions $v_\varepsilon$] \label{t:linf-est-ell-reg}
Let $\Omega$ be an open set of finite measure in $\R^d$ with $d \ge 1$, $k\ge 1$ be an integer, $f_i$ be as in \Cref{subsub:notation-nonlinearity}, and $v_0$ be as in \Cref{subsub:notation-v_0-g_0}. Let $\bar v\in \mathcal{U}_{seg}^{ell}(v_0)$ be the minimizer of $\mathcal J_\infty$ defined in \eqref{e:defintion-of-J-infty}; for every fixed $\varepsilon \in (0,1)$ let $v_\varepsilon=(v_{\varepsilon,1}, \dots, v_{\varepsilon,k})$ be the solution of \eqref{eps-reg-system}.
Then, for every $\varepsilon \in (0,1)$, there exist two constants $\hat{C}_{\varepsilon,1} \ge 0$, $\hat{C}>0$ (independent of $\varepsilon$), such that
\begin{equation}
\|v_\varepsilon(t)-\bar{v}\|_{L^\infty(\Omega)^k} \le \hat{C}_{\varepsilon,1}e^{-\hat{C}t} \quad \forall t \ge 0.
\end{equation}
\end{theorem}

\begin{proof}
Fix $\varepsilon \in (0,1)$. Let $(t_\kappa)_{\kappa\in\N}$ be a decreasing sequence such that $0< t_\kappa \le \frac{1}{2}$ for all $\kappa\in\N$. Let us consider a point $C>\frac{1}{2}$. For every $\kappa\in\N$, we consider the closed interval
$$I_\kappa:=[C-t_{\kappa},C+t_{\kappa}].$$
We notice that, for all $\kappa\in\N$, it holds $I_{\kappa+1}\subset I_\kappa\subset (0,+\infty)$.

Fix $\kappa\in \N$ and consider a function $\phi:\mathbb{R}^+ \to [0,1]$ such that:
\begin{itemize}
\item $\phi(C-t_\kappa)=\phi(C+t_\kappa)=0$;
\item $\phi=1$ on $[C-t_{\kappa+1},C+t_{\kappa+1}]$;
\item $\phi$ is linear between $[C-t_\kappa,C-t_{\kappa+1}]$ and $[C+t_{\kappa+1},C+t_\kappa]$.
\end{itemize}
Let us consider the geodesic distance between $v_\varepsilon$ and $\bar{v}$:
$$d_\varepsilon(x,t):=\sum_{i=1}^k |v_{\varepsilon,i}(x,t)-\bar{v}_i(x,t)|,$$
which solves \eqref{diffin-of-eps-distance}, thanks to \Cref{e:diffin-eps-distance}. Testing \eqref{diffin-of-eps-distance} with the function $\phi^2[d_\varepsilon-M]_+$, where $M>0$, we obtain: 
\begin{align*}
\int_{\Omega \times I_\kappa} &\varepsilon \partial_t d_\varepsilon \partial_t(\phi^2[d_\varepsilon-M]_+) +\partial_td_\varepsilon \phi^2[d_\varepsilon-M]_+ +|\nabla(\phi[d_\varepsilon-M]_+)|^2 \, dxdt\\
&\le \int_{\Omega \times I_\kappa} Ld_\varepsilon\phi^2[d_\varepsilon-M]_+ \, dxdt,
\end{align*}
which can be written in the form
\begin{align*}
\int_{\Omega \times I_\kappa} &\varepsilon|\partial_t(\phi[d_\varepsilon-M]_+)|^2-\varepsilon|\partial_t \phi|^2[d_\varepsilon-M]_+^2 +\partial_td_\varepsilon \phi^2[d_\varepsilon-M]_+ +|\nabla(\phi[d_\varepsilon-M]_+)|^2 \, dxdt \\
&\le \int_{\Omega \times I_\kappa} Ld_\varepsilon\phi^2[d_\varepsilon-M]_+ \, dxdt.
\end{align*}
By the fact that
\begin{align*}
\int_{\Omega \times I_\kappa} \partial_td_\varepsilon \phi^2[d_\varepsilon-M]_+ \, dxdt&= \int_{C-t_\kappa}^{C+t_\kappa} \frac{\phi^2}{2} \frac{d}{dt}\|[d_\varepsilon-M]_+\|^2_{L^2(\Omega)} \, dt \\
&=-\int_{C-t_\kappa}^{C+t_\kappa} \phi \partial_t \phi \|[d_\varepsilon-M]_+\|^2_{L^2(\Omega)} \, dt,
\end{align*}
and the fact that, for every $m \in [0,M)$,
\begin{equation} \label{Mmreleps}
d_\varepsilon[d_\varepsilon-M]_+ \le \frac{2}{M-m}[d_\varepsilon-m]^2_+,
\end{equation}
we obtain
\begin{align*}
\int_{\Omega \times I_\kappa} & \varepsilon|\partial_t(\phi[d_\varepsilon-M]_+)|^2+|\nabla(\phi[d_\varepsilon-M]_+)|^2  \, dxdt \\
&\le \int_{C-t_\kappa}^{C+t_\kappa} (\varepsilon|\partial_t \phi|^2+\phi \partial_t \phi)\|[d_\varepsilon-M]_+\|^2_{L^2(\Omega)} +\frac{2L\phi^2}{M-m}\|[d_\varepsilon-m]_+\|^2_{L^2(\Omega)} \, dt.
\end{align*}
Since $0< \varepsilon < 1$, by the estimates
$$\|[d_\varepsilon-M]_+\|^2_{L^2(\Omega)} \le \|[d_\varepsilon-m]_+\|^2_{L^2(\Omega)},$$
$$0 \le \phi \le 1\quad\text{and}\quad |\partial_t \phi| \le \frac{1}{t_\kappa-t_{\kappa+1}} \le \frac{1}{(t_\kappa-t_{\kappa+1})^2},$$
we get:
\begin{align*}
\varepsilon \int_{\Omega \times I_\kappa} &|\nabla_{x,t}(\phi[d_\varepsilon-M]_+)|^2  \, dxdt \\ 
&\le (2+2L)\left( \frac{1}{(t_\kappa-t_{\kappa+1})^2}+\frac{1}{M-m}\right)\int_{C-t_\kappa}^{C+t_\kappa} \|[d_\varepsilon-m]_+\|^2_{L^2(\Omega)} \, dt.
\end{align*}
Let now 
$$\tilde{p}:=\frac{2d'}{d'-1}\quad\text{and}\quad d':=d+1.$$ 
Thanks to the Gagliardo-Nirenberg-Sobolev inequality applied to the function 
$$\phi[d_\varepsilon-M]_+ \in H^1_0(\Omega \times (C-t_\kappa,C+t_\kappa)),$$
we get
\begin{align*} 
&\left(\int_{\Omega \times I_\kappa} |\phi[d_\varepsilon-M]_+|^\frac{2d'}{d'-1} \, dxdt\right)^\frac{d'-1}{d'}\\
&\qquad\qquad\le \frac{\tilde{C}}{\varepsilon}\left(\frac{1}{(t_\kappa-t_{\kappa+1})^2}+\frac{1}{M-m}\right)\int_{C-t_\kappa}^{C+t_\kappa} \|[d_\varepsilon-m]_+\|^2_{L^2(\Omega)} \, dt\,,
\end{align*} 
where $\tilde{C}>0$ depends only on $\Omega$ and $L$. Since $\phi\equiv 1$ on $I_{\kappa+1}$, we get
\begin{align} \label{estlp*l2eps}
&\left(\int_{\Omega \times I_{\kappa+1}} |[d_\varepsilon-M]_+|^\frac{2d'}{d'-1} \, dxdt\right)^\frac{d'-1}{d'} \\ \notag
&\qquad\qquad\le \frac{\tilde{C}}{\varepsilon}\left(\frac{1}{(t_\kappa-t_{\kappa+1})^2}+\frac{1}{M-m}\right)\int_{\Omega \times I_\kappa} |[d_\varepsilon-m]_+|^2 \, dxdt.
\end{align}
Thanks to the Holder inequality, we get
\begin{align*}
\int_{\Omega \times I_{\kappa+1}}& [d_\varepsilon-M]^2_+ \, dxdt \\
&\le |\{d_\varepsilon \ge M\} \cap ( \Omega \times I_{\kappa+1} )|^\frac{1}{d'}\left(\int_{\Omega \times I_{\kappa+1}} |[d_\varepsilon-M]_+|^\frac{2d'}{d'-1} \,dxdt\right)^\frac{d'-1}{d'} \\
& \le \frac{\tilde{C}}{\varepsilon} |\{d_\varepsilon \ge M\} \cap ( \Omega \times I_{\kappa+1} )|^\frac{1}{d'} \left(\frac{1}{(t_\kappa-t_{\kappa+1})^2}+\frac{1}{M-m}\right)\int_{\Omega \times I_{\kappa}} [d_\varepsilon-m]^2_+ \, dxdt.
\end{align*}
We next observe that, for $m \in (0,M)$,
\begin{align*}
|\{d_\varepsilon \ge M\} \cap ( \Omega \times I_{\kappa+1} )|
&=\int_{\{d_\varepsilon \ge M\} \cap ( \Omega \times I_{\kappa+1} )} 1 \, dxdt \\
& \le \frac{1}{(M-m)^2} \int_{\{d_\varepsilon \ge M\} \cap ( \Omega \times I_{\kappa+1} )} [d_\varepsilon-m]^2_+ \, dxdt \\
& \le \frac{1}{(M-m)^2} \int_{\Omega \times I_{\kappa}} [d_\varepsilon-m]^2_+ \, dxdt,
\end{align*}
hence
\begin{equation} \label{disperdeg}
\begin{array}{ll}\displaystyle\int_{\Omega \times I_{\kappa+1}}&[d_\varepsilon-M]^2_+ \, dxdt\\ 
&\displaystyle\le \frac{\tilde{C}}{\varepsilon}\left(\frac{1}{(t_\kappa-t_{\kappa+1})^2}+\frac{1}{M-m}\right)\frac{1}{(M-m)^\frac{2}{d'}}\left(\int_{\Omega \times I_{\kappa}} [d_\varepsilon-m]^2_+ \, dxdt\right)^{1+\frac{1}{d'}}.
\end{array}
\end{equation}
Let us consider the following sequences for $\kappa \in \mathbb{N}$:
$$N_\kappa:=M\left(1-\frac{1}{2^\kappa}\right); \qquad t_\kappa:=\frac{1}{2}\left(\frac{1}{2}+\frac{1}{2^{\kappa+1}}\right),$$
observing that $N_0=0$, $N_\infty=M$, $t_0=\frac{1}{2}$, and $t_\infty=\frac{1}{4}$. 
Setting
\begin{equation*}
H_\kappa:=\int_{\Omega \times I_{\kappa}} [d_\varepsilon-N_\kappa]^2_+ \, dxdt,
\end{equation*}
and applying \eqref{disperdeg}, we obtain
\begin{align*}
H_{\kappa+1} &\le \frac{\tilde{C}}{\varepsilon}\left(\frac{1}{(t_\kappa-t_{\kappa+1})^2}+\frac{1}{N_{\kappa+1}-N_\kappa}\right)\frac{1}{(N_{\kappa+1}-N_\kappa)^\frac{2}{d'}} (H_\kappa)^{1+\frac{1}{d'}}\\
&=\frac{\tilde{C}}{\varepsilon}\left(4^{\kappa
+3}+\frac{2^{\kappa+1}}{M}\right)\frac{(2^{\kappa+1})^\frac{2}{d'}}{M^\frac{2}{d'}}(H_\kappa)^{1+\frac{1}{d'}}.
\end{align*}
Since $M \le 2$, by the fact that
\begin{equation*}
4^{\kappa+3}+\frac{2^{\kappa+1}}{M} \le \frac{2}{M} 4^{\kappa+3} +\frac{2^{\kappa+1}}{M}\le \frac{4^{\kappa+4}}{M},
\end{equation*}
we get:
\begin{equation*}
H_{\kappa+1} \le \frac{4^4 2^\frac{2}{d'}\tilde{C}}{\varepsilon M^{\frac{2}{d'}+1}}(2^{\frac{2}{d'}+2})^\kappa H_\kappa^{1+\frac{1}{d'}}.
\end{equation*}
Thanks to the classical lemma of De Giorgi, if we take
\begin{equation} \label{est-eps-reg-M}
\frac{4^2 2^\frac{2}{d'}\tilde{C}}{\varepsilon M^{\frac{2}{d'}+1}} = \frac{1}{(2^{\frac{2}{d'}+2})^{d'} H_0^\frac{1}{d'}},
\end{equation}
then
\begin{equation} \label{lim-deg-eps-reg}
\lim_{k \to +\infty} H_k=\int_{\Omega \times [C-\frac{1}{4},C+\frac{1}{4}]} |[d_\varepsilon-M]_+|^2 \, dxdt=0.
\end{equation}
The equation \eqref{est-eps-reg-M} is satisfied if we take
$$M=\left(\frac{4^42^\frac{2}{d'}\tilde{C}}{\varepsilon}(2^{\frac{2}{d'}+2})^{d'}\right)^{\frac{1}{\frac{2}{d'}+1}}H_0^{\frac{\frac{1}{d'}}{\frac{2}{d'}+1}}=\underline{C}_\varepsilon\left(\int_{C-\frac{1}{2}}^{C+\frac{1}{2}} \|d_\varepsilon\|^2_{L^2(\Omega)} \, dt\right)^{\frac{\frac{1}{d'}}{\frac{2}{d'}+1}},$$
and the equation \eqref{lim-deg-eps-reg} implies that
$$\|d_\varepsilon\|_{L^\infty(\Omega \times (C-\frac{1}{4},C+\frac{1}{4}))} \le M=\underline{C}_\varepsilon\left(\int_{C-\frac{1}{2}}^{C+\frac{1}{2}} \|d_\varepsilon \|^2_{L^2(\Omega)} \, dt\right)^{\frac{\frac{1}{d'}}{\frac{2}{d'}+1}}.$$
By \Cref{t:convvepsL2wH1} we get the exponential decay of $\|d_\varepsilon(t)\|^2_{L^2(\Omega)}$, and so by the arbitrariness of $C$ we get the claim.
\end{proof}

In the next lemma, we prove a general interpolation inequality, which we will use in the proof of  \Cref{t:linf-est-par} below. This interpolation inequality is a minor modification of the one from \cite[Proposition 3.3.3 and Lemma 3.3.4]{Imbert2026}; notice that we choose to work with the exponent $\widetilde p$, which is slightly below the exponent $2^\ast=\frac{2d}{d-2}$ of the Gagliardo-Nirenberg-Sobolev's inequality, which allows to have uniform estimates in all dimensions $d$. 

\begin{lemma}[Interpolation inequality]\label{l:interpolation}
Let $\Omega$ be a Lebesgue measurable set in $\R^d$, $d\ge 1$, and
\begin{equation}\label{e:def-exponents-p-c-p-tilde}
p_c:=2+\frac{2}{d}\qquad\text{and}\qquad \widetilde p:=\begin{cases}
\frac{2d}{d-1} \text{ if } d\ge 2,\\
+\infty \text{ if } d=1.
\end{cases}
\end{equation}
Let $I$ be an open interval and $h \in L^2(I,L^{\widetilde p}(\Omega)) \cap L^\infty(I,L^2(\Omega))$. 
Then, $h \in L^{p_c}(\Omega \times I)$ and
\begin{equation} \label{dispcpar}
\|h\|_{L^{p_c}(\Omega \times I)} \le \|h\|_{L^2(I,L^{\widetilde p}(\Omega))}+\|h\|_{L^\infty(I,L^2(\Omega))}.
\end{equation}
\end{lemma}
\begin{proof}
For every $p,q \ge 1$ we have that
\begin{equation*}
\|h\|_{L^p(I,L^q(\Omega))} \le \|h\|^\theta_{L^{p_0}(I,L^{q_0}(\Omega))}\|h\|^{1-\theta}_{L^{p_1}(I,L^{q_1}(\Omega))},
\end{equation*}
where $\frac{1}{p}=\frac{\theta}{p_0}+\frac{1-\theta}{p_1}$, and $\frac{1}{q}=\frac{\theta}{q_0}+\frac{1-\theta}{q_1}$.
We choose $p_0=2$, $q_0=\widetilde p$, $p_1=\infty$, and $q_1=2$. \\
Setting $p=q=p_c$, we obtain that $\theta=\frac{d}{d+1}$ and 
\begin{equation*}
\|h\|_{L^{p_c}(\Omega \times I)} \le \|h\|^\theta_{L^{2}(I,L^{\widetilde p}(\Omega))}\|h\|^{1-\theta}_{L^{\infty}(I,L^{2}(\Omega))},
\end{equation*}
and because for every $a,b\ge0$, $a^\theta b^{1-\theta}\le \theta a+(1-\theta)b$, we obtain the claim.
\end{proof}

\begin{theorem}[$L^\infty$-exponential decay for the segregated parabolic solution $w$] \label{t:linf-est-par}
Let $\Omega$ be an open set of finite measure in $\R^d$ with $d \ge 1$, $k\ge 1$ be an integer, $f_i$ be as in \Cref{subsub:notation-nonlinearity}, and $v_0$ be as in \Cref{subsub:notation-v_0-g_0}. Let $\bar v\in \mathcal{U}_{seg}^{ell}(v_0)$ be the minimizer of $\mathcal J_\infty$ defined in \eqref{e:defintion-of-J-infty}; let $w=(w_1, \dots, w_k) \in \mathcal{U}_{seg}$ be the solution of \eqref{parabolic-system}.
Then, there exist two constants $\hat{C}_1 \ge 0$, $\hat{C}_2>0$ such that
\begin{equation}
\|w(t)-\bar{v}\|_{L^\infty(\Omega)^k} \le \hat{C}_1e^{-\hat{C}_2t} \quad \forall t \ge 0.
\end{equation}
\end{theorem}
\begin{proof}
Consider a decreasing and positive sequence $\{t_\kappa \}_{\kappa\in\N}$ with $t_\kappa\le \frac{1}{2}$ for all $\kappa\in\N$. Let us consider a point $C>\frac{1}{2}$ and the family of closed intervals
$$I_\kappa:=[C-t_{\kappa},C+t_{\kappa}].$$
Let us define the function $\phi:=\phi_{C,\kappa}(t):\mathbb{R}^+ \to [0,1]$ such that $\phi(C-t_\kappa)=\phi(C+t_\kappa)=0$, $\phi\equiv1$ on $[C-t_{\kappa+1},C+t_{\kappa+1}]$ and $\phi$ is linear between $[C-t_\kappa,C-t_{\kappa+1}]$ and $[C+t_{\kappa+1},C+t_\kappa]$. \\
Let us consider the geodesic distance between $w$ and $\bar{v}$:
$$d_\infty(x,t):=\sum_{i=1}^k |w_i(x,t)-\bar{v}_i(x,t)|,$$
which solves \eqref{subcaloricity-of-distance}, thanks to \Cref{e:subcaloricity-distance}. \\
Testing \eqref{subcaloricity-of-distance} with the function $\phi^2[d_\infty-M]_+$, where $M>0$, we obtain
\begin{equation*}
\int_{\Omega \times I_\kappa} \partial_td_\infty \phi^2[d_\infty-M]_+ +|\nabla(\phi[d_\infty-M]_+)|^2 \, dxdt \le L\int_{\Omega \times I_\kappa} d_\infty\phi^2[d_\infty-M]_+ \, dxdt.
\end{equation*}
Now, since 
\begin{align*}
\int_{\Omega \times I_\kappa} \partial_td_\infty \phi^2[d_\infty-M]_+ \, dxdt&= \int_{I_\kappa} \frac{\phi^2}{2} \frac{d}{dt}\|[d_\infty-M]_+\|^2_{L^2(\Omega)} \, dt \\
&=-\int_{I_\kappa} \phi\,\partial_t \phi \|[d_\infty-M]_+\|^2_{L^2(\Omega)} \, dt,
\end{align*}
and since, for every $m \in [0,M)$, we have
\begin{equation} \label{Mmrel}
d_\infty[d_\infty-M]_+ \le \frac{2}{M-m}[d_\infty-m]^2_+,
\end{equation}
we get that
\begin{equation*}
\int_{I_\kappa} \|\nabla(\phi[d_\infty-M]_+)\|^2_{L^2(\Omega)} \, dt \le \int_{I_\kappa}\Big( \phi\,\partial_t \phi \|[d_\infty-M]_+\|^2_{L^2(\Omega)} +\frac{2L\phi^2}{M-m}\|[d_\infty-m]_+\|^2_{L^2(\Omega)} \Big)\, dt.
\end{equation*}
By the fact that $0 \le \phi \le 1$, $|\partial_t \phi| \le \frac{1}{t_\kappa-t_{\kappa+1}}$, and $\|[d_\infty-M]_+\|^2_{L^2(\Omega)} \le \|[d_\infty-m]_+\|^2_{L^2(\Omega)}$, we get:
\begin{equation*}
\int_{I_\kappa} \|\nabla(\phi[d_\infty-M]_+)\|^2_{L^2(\Omega)} \, dt \le (1+2L)\left( \frac{1}{t_\kappa-t_{\kappa+1}}+\frac{1}{M-m}\right)\int_{I_\kappa} \|[d_\infty-m]_+\|^2_{L^2(\Omega)} \, dt,
\end{equation*}
which implies, thanks to Poincaré inequality:
\begin{equation} \label{primdispcpar}
\int_{I_{\kappa+1}} \|[d_\infty-M]_+\|^2_{H^1(\Omega)} \, dt \le \tilde{C}\left(\frac{1}{t_\kappa-t_{\kappa+1}}+\frac{1}{M-m}\right)\int_{I_\kappa} \|[d_\infty-m]_+\|^2_{L^2(\Omega)} \, dt,
\end{equation}
where $\tilde{C}>0$ is a constant that depends only on $\Omega$ and $L$.
Thanks to \eqref{dispcpar} and Sobolev embeddings, we have:
\begin{align} \label{dispcpratic}
\|[d_\infty-M]_+\|_{L^{p_c}(\Omega \times I_{\kappa+1})} 
&\le \|[d_\infty-M]_+\|_{L^2(I_{\kappa+1},L^{\tilde{p}}(\Omega))}+\|[d_\infty-M]_+\|_{L^\infty(I_{\kappa+1},L^2(\Omega))}\\ \notag
&\le C'\|[d_\infty-M]_+\|_{L^2(I_{\kappa+1},H^1(\Omega))}+\|[d_\infty-M]_+\|_{L^\infty(I_{\kappa+1},L^2(\Omega))}, \notag
\end{align}
where the exponents $p_c$ and $\widetilde p$ are given by \eqref{e:def-exponents-p-c-p-tilde}. We notice that we can estimate the first term on the right-hand side by \eqref{primdispcpar}.

We next focus on the term $\|[d_\infty-M]_+\|_{L^\infty(I_{\kappa+1},L^2(\Omega))}$.
Thanks to \Cref{e:subcaloricity-distance}, we know that $d_\infty$ satisfies the differential inequality \eqref{subcaloricity-of-distance}. Testing this differential inequality with functions of the form $\psi(t)[d_\infty-M]_+$, where $\psi$ is a time-dependent non-negative Lipschitz function with compact support on $\mathbb{R}^+$, we get
$$\int_{\mathbb{R}^+} \int_\Omega \partial_t d_\infty \psi(t)[d_\infty-M]_++ \nabla d_\infty \cdot\nabla(\psi(t)[d_\infty-M]_+) -Ld_\infty \psi(t)[d_\infty-M]_+ \, dxdt \le 0,$$
that is
\begin{align*}
\int_{\mathbb{R}^+} \bigg(\frac{\psi(t)}{2} \frac{d}{dt}\|[d_\infty-M]_+\|^2_{L^2(\Omega)}+&\psi(t)\|\nabla[d_\infty-M]_+\|^2_{L^2(\Omega)}\\
&-L\psi(t)\int_\Omega d_\infty[d_\infty-M]_+ \, dx\bigg) \, dt \le0.
\end{align*}
By the fact that $\psi(t)\|\nabla[d_\infty-M]_+\|^2_{L^2(\Omega)} \ge 0$, and by the arbitrariness of $\psi$, we get:
$$\frac{d}{dt}\|[d_\infty-M]_+\|^2_{L^2(\Omega)} \le 2L\int_\Omega d_\infty[d_\infty-M]_+ \, dx,$$
and thanks to \eqref{Mmrel}, we get
\begin{equation} \label{normdiffaus1}
\frac{d}{dt}\|[d_\infty-M]_+\|^2_{L^2(\Omega)} \le \frac{4L}{M-m}\|[d_\infty-m]_+\|^2_{L^2(\Omega)}.
\end{equation}
Integrating \eqref{normdiffaus1} in an arbitrary interval $(s,t)$, we get:
\begin{equation} \label{normdiffaus2}
\|[d_\infty(t)-M]_+\|^2_{L^2(\Omega)} \le \|[d_\infty(s)-M]_+\|^2_{L^2(\Omega)} + \frac{4L}{M-m} \int_s^t \|[d_\infty(\sigma)-m]_+\|^2_{L^2(\Omega)} \, d\sigma.
\end{equation}
For every fixed $t \in I_{\kappa+1}$, we integrate the above inequality on $s \in (C-t_\kappa, C-t_{\kappa+1})$, obtaining:
\begin{align*}
&(t_\kappa-t_{\kappa+1})\|[d_\infty(t)-M]_+\|^2_{L^2(\Omega)}   \\
& \le \int_{C-t_\kappa}^{C-t_{\kappa+1}} \|[d_\infty(s)-M]_+\|^2_{L^2(\Omega)} \, ds + \frac{4L(t_\kappa-t_{\kappa+1})}{M-m} \int_{C-t_\kappa}^t \|[d_\infty(\sigma)-m]_+\|^2_{L^2(\Omega)} \, d\sigma \\
& \le \int_{C-t_\kappa}^{C+t_{\kappa}} \|[d_\infty(s)-m]_+\|^2_{L^2(\Omega)} \, ds + \frac{4L(t_\kappa-t_{\kappa+1})}{M-m} \int_{C-t_\kappa}^{C+t_{\kappa}} \|[d_\infty(d)-m]_+\|^2_{L^2(\Omega)} \, ds.
\end{align*}
So we get:
\begin{equation} \label{monsubcal}
\|[d_\infty-M]_+\|^2_{L^\infty(I_{\kappa+1},L^2(\Omega))} \le (4L+1)\left(\frac{1}{t_\kappa-t_{\kappa+1}}+\frac{1}{M-m}\right)\int_{I_\kappa} \|[d_\infty-m]_+\|^2_{L^2(\Omega)} \, dt.
\end{equation}
Using \eqref{primdispcpar} and \eqref{monsubcal} in \eqref{dispcpratic}, we obtain:
\begin{equation} \label{ineq-lpc-l2}
\|[d_\infty-M]_+\|^2_{L^{p_c}(\Omega \times I_{\kappa+1})} \le \bar{C}\left(\frac{1}{t_\kappa-t_{\kappa+1}}+\frac{1}{M-m}\right)\int_{I_\kappa} \|[d_\infty-m]_+\|^2_{L^2(\Omega)} \, dt,
\end{equation}
where $\bar{C}>0$ is a constant.
Thanks to the H\"older inequality with exponents $\frac{p_c}{2}$ and $\frac{p_c}{p_c-2}$, and \eqref{ineq-lpc-l2}, we get
\begin{align*}
&\int_{I_{\kappa+1}} \|[d_\infty-M]_+\|^2_{L^2(\Omega)} \, dt =\int_{\Omega \times I_{\kappa+1}} [d_\infty-M]_+^2 \, dxdt \\
&\le |\{d_\infty \ge M\} \cap \{ \Omega \times I_{\kappa+1} \}|^\frac{p_c-2}{p_c}\left(\int_{\Omega \times I_{\kappa+1}} |[u-M]_+|^{p_c} \,dxdt\right)^\frac{2}{p_c} \\
& \le \bar{C} |\{d_\infty \ge M\} \cap \{ \Omega \times I_{\kappa+1} \}|^\frac{p_c-2}{p_c} \left(\frac{1}{t_\kappa-t_{\kappa+1}}+\frac{1}{M-m}\right)\int_{I_\kappa} \|[d_\infty-m]_+\|^2_{L^2(\Omega)} \, dt.
\end{align*}
We observe that, for $m \in (0,M)$,
\begin{align*}
|\{d_\infty \ge M\} \cap (\Omega \times I_{\kappa+1})|
&=\int_{\{d_\infty \ge M\} \cap ( \Omega \times I_{\kappa+1})} 1 \, dxdt \\
& \le \frac{1}{(M-m)^2} \int_{\{u \ge M\} \cap ( \Omega \times I_{\kappa+1})} [d_\infty-m]^2_+ \, dxdt \\
& \le \frac{1}{(M-m)^2} \int_{I_\kappa} \|[d_\infty-m]_+\|^2_{L^2(\Omega)} \, dt.
\end{align*}
Thus, setting $q:=\frac{p_c-2}{p_c}$, we get 
\begin{equation} \label{ric-par-est}
\int_{I_{\kappa+1}} \|[d_\infty-M]_+\|^2_{L^2(\Omega)} \, dt \le \frac{\bar{C}}{(M-m)^{2q}}\left(\frac{1}{t_\kappa-t_{\kappa+1}}+\frac{1}{M-m}\right) \left(\int_{I_\kappa} \|[d_\infty-m]_+\|^2_{L^2(\Omega)} \, dt \right)^{1+q}.
\end{equation}
Let us consider the following sequences for $\kappa \in \mathbb{N}$:
$$N_\kappa:=M\left(1-\frac{1}{2^\kappa}\right); \qquad t_\kappa:=\frac{1}{2}\left(\frac{1}{2}+\frac{1}{2^{\kappa+1}}\right),$$
observing that $N_0=0$, $N_\infty=M$, $t_0=\frac{1}{2}$, and $t_\infty=\frac{1}{4}$. 
Setting
\begin{equation*}
H_\kappa:=\int_{I_\kappa} \|[d_\infty-N_\kappa]_+\|^2_{L^2(\Omega)} \, dt,
\end{equation*}
and applying \eqref{ric-par-est}, we obtain
\begin{align*}
H_{\kappa+1} &\le \frac{\bar{C}}{(N_{\kappa+1}-N_\kappa)^{2q}}\left(\frac{1}{t_\kappa-t_{\kappa+1}}+\frac{1}{N_{\kappa+1}-N_\kappa}\right) (H_\kappa)^{1+q}\\
&=\frac{4^q\bar{C}}{M^{2q}}\left(8+\frac{2}{M}\right)(2^{2q+1})^kH_k^{1+q}.
\end{align*}
Thanks to the classical lemma of De Giorgi, we have that if 
$$\frac{4^q\bar{C}}{M^{2q}}\left(8+\frac{2}{M}\right) \le \frac{1}{(2^{2q+1})^\frac{1}{q} H_0^q},$$
which is satisfied, considering that $8 \le \frac{16}{M}$, if we take
\begin{equation} \label{est-par-M}
\frac{18\bar{C}4^q}{M^{2q+1}} = \frac{1}{(2^{2q+1})^\frac{1}{q} H_0^q},
\end{equation}
then
\begin{equation} \label{lim-deg-par}
\int_{C-\frac{1}{4}}^{C+\frac{1}{4}} \|[d_\infty-M]_+\|^2_{L^2(\Omega)} \, dt=\lim_{k \to +\infty} H_k=0.
\end{equation}
We notice that the equation \eqref{est-par-M} is satisfied if we take
$$M:=(18\bar{C}4^q2^{2+\frac{1}{q}})^{\frac{1}{2q+1}}H_0^{\frac{q}{2q+1}}=\underline{C}\left(\int_{C-\frac{1}{2}}^{C+\frac{1}{2}} \|d_\infty \|^2_{L^2(\Omega)} \, dt\right)^{\frac{q}{2q+1}}.$$
Thus, the equation \eqref{lim-deg-par} implies that
$$\|d_\infty\|_{L^\infty(\Omega \times (C-\frac{1}{4},C+\frac{1}{4}))} \le M=\underline{C}\left(\int_{C-\frac{1}{2}}^{C+\frac{1}{2}} \|d_\infty\|^2_{L^2(\Omega)} \, dt\right)^{\frac{q}{2q+1}}.$$
By \Cref{t:convvepsL2wH1} we get the exponential decay of $\|d_\infty(t)\|^2_{L^2(\Omega)}$, and so by the arbitrariness of the midpoint $C$ of the interval $I_0=(C-\sfrac12,C+\sfrac12)$, we get the claim.
\end{proof}

\appendix

\section{Energy estimates for $w$}\label{app:energy-estimates-w}
In this section, we prove uniform bound in time (\Cref{corstimew})  for the energy of the solution $w$ to the segregated parabolic system, which we use in the proof of \Cref{t:convvepsL2wH1}. The proof is essentially contained in \cite{AudritoSerraTilli2021}, where the analogous estimates are given directly for the approximating functions $v_\eps$. We start with the following lemma.

\begin{lemma}[Space-time estimates on $w$] \label{stimew}
Let $\Omega$ be an open set of finite Lebesgue measure in $\R^d$ and let $w=(w_1,\dots,w_k):\Omega\times \R^+\to \R^k$ be a solution to the parabolic segregation problem \eqref{e:definition-class-S-system} obtained via the approximation procedure \eqref{conv2audsertil} from Theorem \ref{teo3audsertil}. 
Then:
\begin{equation} \label{stimaw1}
\int_\tau^{\tau+T} \int_\Omega |\nabla w|^2 \, dxdt \le CT \quad \forall \tau \ge0, \quad \forall T>0, 
\end{equation}
\begin{equation} \label{stimaw2}
\|w\|_{L^\infty(\Omega \times \mathbb{R}^+)^k} \le C,
\end{equation}
\begin{equation} \label{stimaw3}
\int_0^{+\infty} \int_\Omega |\partial_t w|^2 \, dxdt \le C,
\end{equation}
for some constant $C>0$.
\end{lemma}
\begin{proof}
By \Cref{teo3audsertil} we know that exists a sequence $v_{\varepsilon_n}$ such that 
$$v_{\varepsilon_n} \rightharpoonup w \quad \text {weakly in $\mathcal{U}$, and pointwise a.e. in $\Omega \times \mathbb{R}^+$,}$$
that satisfies, by \ref{stimave1}, \ref{stimave2}, \ref{stimave3}:
$$\int_\tau^{\tau+T} \int_\Omega |\nabla v_{\varepsilon_n}|^2 \, dxdt \le CT \quad \forall \tau \ge0, \quad \forall T \ge \varepsilon_n, $$
$$\|v_{\varepsilon_n}\|_{L^\infty(\Omega \times \mathbb{R}^+)^k} \le C,$$
$$\int_0^{+\infty} \int_\Omega |\partial_t v_{\varepsilon_n}|^2 \, dxdt \le C.$$
Now we take two fixed values $\tau \ge 0$ and $\delta>0$, and we consider the sequence $\set{\varepsilon_n}_{n\ge N_\delta}$ where $N_\delta$ is such that $\varepsilon_n < \delta$ for all $n \ge N_\delta$. \\
So we have that, by the weak convergence, for every fixed $\tau \ge 0$ and $T \ge \delta$, and for every $i=1, \dots k$:
$$\|\nabla w_i\|^2_{L^2(\Omega \times (\tau, \tau+T))} \le \liminf_{n \to +\infty} \int_\tau^{\tau+T} \int_\Omega |\nabla v_{\varepsilon_n,i}|^2 \, dxdt \le CT, $$
and so, summing on $i=1, \dots k$, there exists a constant $C>0$ such that
$$\int_\tau^{\tau+T} \int_\Omega |\nabla w|^2 \, dxdt \le CT \quad \forall \tau \ge0, \quad \forall T\ge \delta, \quad \forall \delta>0,$$
and so for the arbitrariness of $\delta>0$ we obtain \ref{stimaw1}. \\
We observe that \ref{stimaw2} is true for the properties of the weak* convergence. \\
Now, for every fixed $T>0$, by the weak convergence, for every $i=1, \dots, k$, we have:
$$\|\partial_t w_i\|^2_{L^2(\Omega \times (0,T))} \le  \liminf_{n \to +\infty} \int_0^T \int_\Omega |\partial_t v_{\varepsilon_n,i}|^2 \, dxdt \le C, $$
and so, summing on $i=1, \dots, k$, there exists a constant $C>0$ such that
$$\int_0^T \int_\Omega |\partial_t w|^2 \, dxdt \le C, \quad \forall T>0,$$
and so for the arbitrariness of $T>0$ we obtain \ref{stimaw3}.
\end{proof}

\begin{prop}[Uniform $H^1$ estimate in time for $w$] \label{corstimew}
Let $\Omega$ be an open set of finite Lebesgue measure in $\R^d$ and let $w=(w_1,\dots,w_k):\Omega\times [0,+\infty)\to \R^k$ be a solution to the parabolic segregation problem \eqref{e:definition-class-S-system} obtained via the approximation procedure \eqref{conv2audsertil} from Theorem \ref{teo3audsertil}. Then, there exists a constant $C>0$ such that
\begin{equation} \label{stmaH1wt}
\|w(t)\|_{H^1(\Omega)^k} \le C \quad \text{for a.e.} \, t \in \mathbb{R}^+.
\end{equation}
\end{prop}
\begin{proof}
By \eqref{stimaw1} we know that:
$$\frac{1}{T}\int_\tau^{\tau+T} \|\nabla w_i(t)\|^2_{L^2(\Omega)} \, dt \le C \quad \forall \tau \ge0, \quad \forall T>0.$$
Then, for every Lebesgue point $\tilde{\tau}>0$ of the function $t\mapsto \|\nabla w_i(t)\|^2_{L^2(\Omega)}$, we have
$$\|\nabla w_i(\tilde{\tau})\|^2_{L^2(\Omega)}=\lim_{T \to 0} \frac{1}{T}\int_{\tilde{\tau}}^{\tilde{\tau}+T} \|\nabla w_i(t)\|^2_{L^2(\Omega)} \, dt \le C.$$
So we have that
$$\|\nabla w_i(t)\|^2_{L^2(\Omega)} \le C \quad \forall t \,\, \text{Lebesgue point of $\|\nabla w_i\|^2_{L^2(\Omega)}$}, \quad \forall i=1,\dots,k.$$
Considering the initial datum $v_0$, and calling $C(\Omega)$ the Poincaré constant, we have that:
\begin{align*}
\|w(t)\|_{L^2(\Omega)^k} &\le \|w(t)-v_0\|_{L^2(\Omega)^k} +\|v_0\|_{L^2(\Omega)^k} \\
& \le C(\Omega)\bigl(\|\nabla w(t)\|_{L^2(\Omega)^k}+\|\nabla v_0\|_{L^2(\Omega)^k}\bigr) +\|v_0\|_{L^2(\Omega)^k} \le C,
\end{align*}
for almost-every $t \in \mathbb{R}^+$. This concludes the proof of \eqref{stmaH1wt}.
\end{proof}

\section{Concavity estimates}\label{app:concavity-estimates}

The next lemma contains two concavity estimates for general $C^{1,1}$ functions over $\R$. We will use these estimates in order to estimate the nonlinear terms in the points (F.1), (F.2) and (F.3) in Part 3 of the proof of the epiperimetric inequality (\Cref{l:epiperimetric-inequality}).

\begin{lemma}[Quasi-concavity inequalities]
Let $H_1,H_2:\mathbb{R} \to \mathbb{R}$ be $C^{1,1}$ functions with $H_1(0)=H_2(0)=H'_1(0)=H'_2(0)=0$, and let us denote with $h_1,h_2:\R\to\R$ the derivatives respectively of $H_1$ and $H_2$. Let $L$ be a constant such that $L\ge \|h_1'\|_{L^\infty(\mathbb R)}$ and $L\ge \|h_2'\|_{L^\infty(\mathbb R)}$. \\
Then, for every $a,b>0$, we have the estimates
\begin{align} \label{appendix11}
&(1-\mu)H_1(a)+\mu H_1(b)-H_1((1-\mu)a+\mu b) \le \frac{L}{2} \mu (1-\mu)|a-b|^2\quad \text{for} \,\, 0\le \mu\le 1; \\ \label{appendix12}
&(1-\mu)H_1(a)+\mu H_2(b)-H_1((1-\mu)a-\mu b) \le \frac{L}{2} \mu (1-\mu)|a+b|^2 \quad \text{for} \,\, 0\le \mu \le \frac{a}{a+b}.
\end{align}
\end{lemma}
\begin{proof}
First we prove \eqref{appendix11}.
Let us suppose, without loss of generality, that $a \ge b$.
\begin{align*}
&(1-\mu)H_1(a)+\mu H_1(b)-H_1((1-\mu)a+\mu b) \\
&=(1-\mu)\int_0^a h_1(s) \,ds +\mu \int_0^b h_1(s) \, ds -\int_0^{(1-\mu)a+\mu b} h_1(s) \, ds \\
&=\int_{(1-\mu)a+\mu b}^a h_1(s) \, ds -\mu \int_b^a h_1(s) \, ds \\
&=\mu(a-b)\int_0^1 h_1(\mu(a-b)s'+(1-\mu)a+\mu b) \, ds'-\mu(a-b)\int_0^1 h_1((a-b)s'+b) \, ds' \\
& \le \mu(a-b) \int_0^1 |h_1(\mu(a-b)s'+(1-\mu)a+\mu b)-h_1((a-b)s'+b)| \, ds' \\
& \le L\mu(a-b) \int_0^1 |(\mu-1)(a-b)(s'-1)| \, ds' \\
&=L\mu(1-\mu)|a-b|^2 \int_0^1 1-s' \, ds'=\frac{L}{2}\mu(1-\mu)|a-b|^2.
\end{align*}
Let us prove \eqref{appendix12}:
\begin{align*}
&(1-\mu)H_1(a)+\mu H_2(b)-H_1((1-\mu)a-\mu b) \\
&=(1-\mu)\int_0^a h_1(s) \, ds+\mu \int_0^b h_2(s) \, ds-\int_0^{(1-\mu)a-\mu b} h_1(s) \, ds \\
&=(1-\mu)a\int_0^1 h_1(as') \,ds'+\mu b \int_0^1 h_2(bs') \, ds'-[(1-\mu)a-\mu b]\int_0^1 h_1\bigl(((1-\mu)a-\mu b)s' \bigr) \, ds' \\
&=(1-\mu)a\int_0^1 h_1(as')-h_1\bigl(((1-\mu)a-\mu b)s' \bigr) \, ds' +\mu b \int_0^1 h_1\bigl(((1-\mu)a-\mu b)s' \bigr)+h_2(bs') \, ds' \\
& \le (1-\mu)a\int_0^1 |h_1(as')-h_1\bigl(((1-\mu)a-\mu b)s' \bigr)| \, ds' \\
&\quad +\mu b \int_0^1 |h_1\bigl(((1-\mu)a-\mu b)s' \bigr)-h_1(0)|+|h_2(bs')-h_2(0)| \, ds'.
\end{align*}
Now, since 
$$\mu\le\frac{a}{a+b}\quad\Rightarrow\quad a(1-\mu)\ge \frac{ab}{a+b}\ge b\mu,$$
we get that $a(1-\mu)-b\mu>0$ and so, using the Lipschitz bounds on $h_1,h_2$, we get 
\begin{align*}
(1-\mu)H_1(a)&+\mu H_2(b)-H_1((1-\mu)a-\mu b) \\
&\le \frac{L}{2}\mu(1-\mu)(a+b)a+\frac{L}{2}\mu b((1-\mu)a-\mu b)+\frac{L}{2}\mu b^2
= \frac{L}{2}\mu(1-\mu)|a+b|^2.\qedhere
\end{align*}
\end{proof}

\subsection*{AI statement}
This project started in 2024 as part of the PhD thesis of the first author.\\ No AIs and/or LLMs have been used in any way and at any stage of this project. All the results, ideas, computations, explanations and remarks in the present paper are entirely due to the authors Federico Lai and Bozhidar Velichkov.

\subsection*{Acknowledgements}
Both authors acknowledge the MIUR Excellence Department Project awarded to the Department of Mathematics - University of Pisa (CUP I57G22000700001). F.L. is a member of INdAM-GNAMPA.
B.V. was supported by the European Research Council's (ERC) project ERC FiRM - \it Fine structure and regularity of moving and stationary free interfaces \rm  (grant agreement No. 101230705).

\bibliographystyle{acm}
\bibliography{biblio}

%\bibliographystyle{aomalpha} 
%\bibliography{biblio.bib}
\end{document}